\documentclass[11pt]{article}

\usepackage{fancyhdr}
\makeatletter
\usepackage{kpfonts}
\usepackage[sf,bf,small,raggedright,compact]{titlesec}

\renewcommand\maketitle{\par
  \begingroup
    \renewcommand\thefootnote{\@fnsymbol\c@footnote}%
    \def\@makefnmark{\rlap{\@textsuperscript{\normalfont\@thefnmark}}}%
    \long\def\@makefntext##1{\parindent 1em\noindent
            \hb@xt@1.8em{%
                \hss\@textsuperscript{\normalfont\@thefnmark}}##1}%
    \newpage
    \global\@topnum\z@   
    \@maketitle
    \@thanks
  \endgroup
  \setcounter{footnote}{0}%
  \global\let\thanks\relax
  \global\let\maketitle\relax
  \global\let\@maketitle\relax
  \global\let\@thanks\@empty
  \global\let\@author\@empty
  \global\let\@date\@empty
  \global\let\@title\@empty
  \global\let\title\relax
  \global\let\author\relax
  \global\let\date\relax
  \global\let\and\relax
}

\renewcommand{\and}{ }

\def\@maketitle{%
  \newpage
  \null
  \newlength{\@gnat}
  \setlength{\@gnat}{2em}
  \addtolength{\@gnat}{-0.4in}
  \vskip \@gnat%
  \begin{flushleft}%
  \let \footnote \thanks
    {\Large\sffamily\bfseries \@title   \par}%
    \vskip 1.5em%
    {
      \lineskip .5em%
      {\normalsize\itshape\@author} \\[1em]
      {\normalsize \@date}
    }%
  \end{flushleft}%
  \par
  \vskip 1em}

\renewenvironment{abstract}
{\hrule\vskip 1ex \noindent\textsc{Abstract.}}{\vskip 1ex \hrule}

\usepackage[dvipsnames,table]{xcolor}
\usepackage{hyperref}
\definecolor{linkblue}{named}{MidnightBlue}
\hypersetup{colorlinks=true, linkcolor=linkblue,  anchorcolor=linkblue,
	citecolor=linkblue, filecolor=linkblue, menucolor=linkblue,
	urlcolor=linkblue}

\usepackage{marvosym}
\renewcommand*{\@fnsymbol}[1]{\ensuremath{\ifcase#1 %
   \or \text{\Mercury}
   \or \text{\Earth}
   \or \text{\Mars}
   \or \text{\Jupiter}
   \or \text{\Saturn}
   \or \text{\Uranus}
   \or \text{\Neptune}
   \or \text{\Pluto}
  \else\@ctrerr\fi}}
\makeatother

\makeatletter
\usepackage{amsfonts}
\usepackage{amsthm}
\usepackage{thmtools}
\usepackage{thm-restate}

\usepackage[nameinlink,noabbrev,capitalise]{cleveref}

\declaretheorem[name=Theorem,numberwithin=section]{thm}
\crefname{thm}{Theorem}{Theorems}
\declaretheorem[name=Lemma,sibling=thm]{lem}
\crefname{lem}{Lemma}{Lemmas}
\declaretheorem[name=Proposition,sibling=thm]{prop}
\declaretheorem[name=Corollary,sibling=thm]{cor}
\declaretheorem[name=Remark,sibling=thm]{rmk}

\crefname{obs}{Observation}{Observations}

\newtheorem{assumption}{Assumption}

\crefname{assumption}{Assumption}{Assumption}

\crefname{proc}{Procedure}{Procedure}

\theoremstyle{definition}

\newtheorem{defn}{Definition}
\crefname{defn}{Definition}{Definition}

\crefname{rem}{Remark}{Remark}

\crefname{lesson}{Lesson}{Lesson}

\crefname{op}{Open Problem}{Open Problem}

\crefname{prb}{Problem}{Problem}

\theoremstyle{plain}

\newcommand{\keywords}[1]{\noindent\textbf{Keywords.} #1}

\allowdisplaybreaks
\definecolor{brightmaroon}{rgb}{0.76, 0.13, 0.28}
\definecolor{linkblue}{rgb}{0, 0.337, 0.227}
\newcommand{\defin}[1]{\emph{\textcolor{brightmaroon}{#1}}}
\def\mathcolor#1#{\@mathcolor{#1}}
\def\@mathcolor#1#2#3{%
  \protect\leavevmode
  \begingroup
    \color#1{#2}#3%
  \endgroup
}

\makeatother

\usepackage{float,subcaption}
\usepackage[T1]{fontenc}
\usepackage[utf8]{inputenc}
\usepackage{mathtools}
\usepackage{bm}
\usepackage[inline]{enumitem}
\usepackage[longnamesfirst,numbers,sort&compress]{natbib}

\usepackage{microtype,needspace}
\usepackage{tikz}
\usetikzlibrary{arrows.meta,calc,decorations.markings}
\definecolor{flowA}{rgb}{0.271,0.353,0.635} 
\definecolor{flowB}{rgb}{0.800,0.212,0.227} 
\definecolor{flowC}{rgb}{0.286,0.498,0.314} 
\colorlet{ink}{black}
\colorlet{accent}{flowB}
\colorlet{flowD}{ink} 
\definecolor{shadeblue}{HTML}{1F6FB2}
\definecolor{shadeink}{HTML}{173651}
\colorlet{ballfill}{shadeblue!7}
\colorlet{hue0}{flowB}
\colorlet{hue1}{ink!50}
\colorlet{hue2}{flowC}
\colorlet{hue3}{flowA}
\colorlet{hue4}{ink}
\tikzset{
  >=Stealth,line cap=round,line join=round,
  ball/.style={draw=ink!60,thick,fill=ballfill},
  dot/.style={circle,fill=#1,draw=white,line width=.4pt,inner sep=0pt,minimum size=5pt},
  dot/.default=ink,
  hollow/.style={circle,fill=white,draw=#1,line width=1pt,inner sep=0pt,minimum size=4.4pt},
  hollow/.default=ink,
  vec/.style={->,line width=1.1pt,draw=#1,-{Stealth[length=2.1mm,width=1.7mm]}},
  mid/.style={postaction={decorate},decoration={markings,
     mark=at position .57 with {\arrow{Stealth[length=2.2mm,width=1.8mm]}}}},
  tag/.style={font=\scriptsize,inner sep=1.5pt},
  ptitle/.style={font=\small\sffamily,text=ink},
}

\colorlet{revisiontone}{black}
\newcommand{\revisioncolour}{%
  \color{revisiontone}%
  \hypersetup{linkcolor=revisiontone,citecolor=revisiontone,urlcolor=revisiontone}}
\newcommand{\revision}[1]{{\revisioncolour#1}}
\DeclareCaptionFont{revisionink}{\color{revisiontone}}
\hypersetup{pdftitle={Vector Flows with Arbitrary Norms},
  pdfauthor={Bobby Miraftab and Nikolay Ulyanov},
  bookmarksnumbered=true}
\makeatletter
\renewcommand*\l@section[2]{%
  \addvspace{.32em}%
  \@dottedtocline{1}{0em}{1.65em}{#1}{#2}}
\makeatother
\setlist{itemsep=2pt,topsep=4pt,parsep=0pt,leftmargin=1.8em}
\crefname{appendix}{Appendix}{Appendices}
\Crefname{appendix}{Appendix}{Appendices}
\crefname{cor}{Corollary}{Corollaries}
\crefname{prop}{Proposition}{Propositions}
\crefname{rmk}{Remark}{Remarks}
\crefname{exa}{Example}{Examples}
\crefname{defn}{Definition}{Definitions}

\newcommand{\ZZ}{\mathbb{Z}}

\newcommand{\RR}{\mathbb{R}}
\newcommand{\CC}{\mathbb{C}}

\newcommand{\Ccal}{\mathcal{C}}
\newcommand{\SSS}{\mathbb{S}}

\newcommand{\DD}{\mathbb{D}}
\newcommand{\cO}{\mathcal{O}}
\newcommand{\dd}{\mathrm{d}}
\newcommand{\SO}{\mathrm{SO}(3)}
\newcommand{\hb}{\widehat\beta}
\newcommand{\Fb}{F_0^{\flat}}
\DeclareMathOperator{\re}{Re}
\DeclareMathOperator{\sign}{sign}

\title{\MakeUppercase{Vector Flows with Arbitrary Norms}%
  \thanks{This research was partly funded by NSERC.}}

\author{Bobby Miraftab\thanks{School of Computer Science, Carleton University, Ottawa, Canada}\quad Nikolay Ulyanov\thanks{Independent Researcher, Berlin, Germany}}

\date{}

\begin{document}

\maketitle
\thispagestyle{plain}

\begin{abstract}
A unit-sphere flow assigns a vector of norm one to each oriented edge
of a graph so that flow is conserved at every vertex. We prove that
for every norm on $\RR^3$ the Petersen graph admits a unit-sphere flow
whose five spoke values span a plane. In a normed plane, the cubic
graphs admitting a unit-sphere flow are precisely the bipartite ones
unless the unit ball is a parallelogram, in which case they are
precisely the $3$-edge-colourable ones. For every strictly convex
norm on $\RR^2$, a graph of maximum degree at most four admits a
unit-sphere flow if and only if it admits a nowhere-zero $3$-flow.
\revision{For every integer $n\ge2$ we construct a simple planar graph
with $4n+2$ vertices, maximum degree four, and circular flow number
$3+1/n$. This equivalence shows that the graphs in this family
are counterexamples to a conjecture of Li, Li, Luo, and Su.}
In dimension at least three, we determine the minimum size of an
antipodally closed set of unit vectors that supports a flow on every
graph with a nowhere-zero $4$-flow. The minimum is eight if some
two-dimensional subspace has a parallelogram as its unit ball, and
twelve otherwise. 
\end{abstract}

\medskip
{\small

\par}

\medskip
{\setlength{\parskip}{0pt}\tableofcontents}
\clearpage

\section*{Generative AI disclosure}
The authors used OpenAI's ChatGPT and Anthropic's Claude for language
editing, literature searches, and the exploration of examples and
proofs. 
In particular, ChatGPT also assisted in finding the ten-vertex counterexample,
\revision{extending it to an infinite family,}
formulating the sharp bound for sets of unit vectors, and checking
computations. The authors take full responsibility for the content of
the manuscript.

\section{Introduction}\label{sec:intro}

Can one assign a unit vector to each edge of an oriented graph so that
at each vertex the incoming and outgoing vectors have the same sum?
For the Petersen graph the answer depends only on the dimension. No
normed plane admits such a flow on this graph. Our main result is that
every three-dimensional normed space does. Moreover, we can choose the
flow so that the five vectors on the spokes span a plane, even though
the full set of edge values must span the whole space.

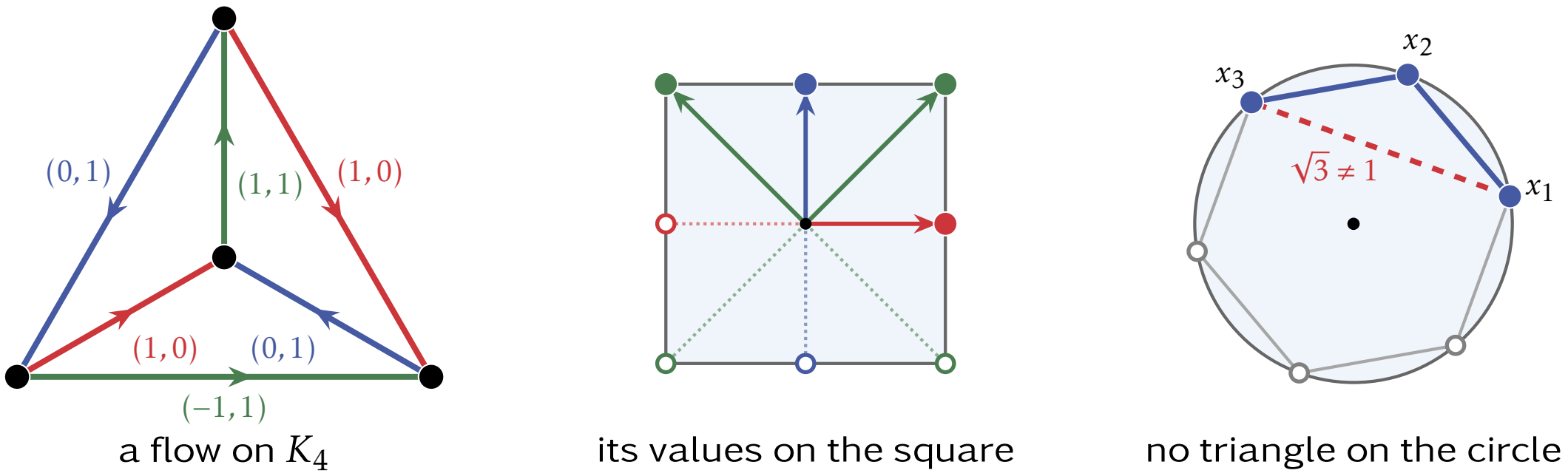
\begin{figure}[htbp]
\centering
\begin{tikzpicture}
 \begin{scope}[shift={(-5.2,-.3)},scale=1.32]
  \coordinate (a) at (90:1.62); \coordinate (b) at (210:1.62);
  \coordinate (c) at (330:1.62); \coordinate (d) at (0,0);
  \draw[flowA,line width=1.5pt,mid] (a)--node[tag,above left=0pt]{$(0,1)$}(b);
  \draw[flowA,line width=1.5pt,mid] (c)--coordinate(cd)(d);
  \draw[flowB,line width=1.5pt,mid] (a)--node[tag,above right=0pt]{$(1,0)$}(c);
  \draw[flowB,line width=1.5pt,mid] (b)--coordinate(bd)(d);
  \draw[flowC,line width=1.5pt,mid] (d)--node[tag,right=1pt,pos=.3]{$(1,1)$}(a);
  \draw[flowC,line width=1.5pt,mid] (b)--node[tag,below=2pt]{$(-1,1)$}(c);
  \node[tag,text=flowB] at (-.4,-.63) {$(1,0)$}; \node[tag,text=flowA] at (.4,-.63) {$(0,1)$};
  \foreach \p in {a,b,c,d} \node[dot,minimum size=6.5pt] at (\p) {};
 \end{scope}
 \begin{scope}[scale=1.25]
  \draw[ball] (-1,-1) rectangle (1,1);
  \foreach \x/\y/\c in {0/1/flowA,1/0/flowB,1/1/flowC,-1/1/flowC}{
    \draw[vec=\c,shorten >=2pt] (0,0)--(\x,\y);
    \node[dot=\c,minimum size=6pt] at (\x,\y) {};
    \draw[\c!63,densely dotted,thick] (0,0)--(-\x,-\y);
    \node[hollow=\c] at (-\x,-\y) {};}
  \fill[ink] (0,0) circle (1.2pt);
 \end{scope}
 \begin{scope}[shift={(4.9,0)},scale=1.42]
  \draw[ball] (0,0) circle (1);
  \draw[ink!35,thick] (10:1)--(70:1)--(130:1)--(190:1)--(250:1)--(310:1)--cycle;
  \draw[flowA,line width=1.4pt] (10:1)--(70:1)--(130:1);
  \draw[accent,line width=1.4pt,dashed] (10:1)--node[tag,below left=-2pt,accent]{$\sqrt3\neq1$}(130:1);
  \foreach \t/\n in {10/1,70/2,130/3}{
    \node[dot=flowA,minimum size=6pt] at (\t:1) {};
    \node[tag] at (\t:1.2) {$x_\n$};}
  \foreach \t in {190,250,310} \node[hollow=ink!50] at (\t:1) {};
  \fill[ink] (0,0) circle (1.1pt);
 \end{scope}
 \node[ptitle] at (-5.2,-2.05) {a flow on $K_4$};
 \node[ptitle] at (0,-2.05) {its values on the square};
 \node[ptitle] at (4.9,-2.05) {no triangle on the circle};
\end{tikzpicture}
\caption{A flow on $K_4$ whose values lie on a square, and the obstruction
on the Euclidean circle. On the left, the colours
show the three perfect matchings of $K_4$, and the values satisfy the flow
equation at every vertex. In the middle, all six values and their negatives
lie on the boundary of a square. On the right, a triangle in the graph would
require three points of the unit sphere at pairwise distance one. On the
Euclidean circle, successive unit chords taken in the same direction
form a regular hexagon.}
\label{fig:k4}
\end{figure}

For other graphs the answer also depends on the shape of the unit ball.
Consider $K_4$.
The assignment in \Cref{fig:k4} gives a flow with all values on the
boundary of a square centred at the origin. No such flow exists on the
Euclidean circle. We show that the parallelograms are exactly the planar
unit balls that admit such a flow on $K_4$. The same distinction governs
all cubic graphs.

\subsection{Flows and norms}\label{sec:preliminaries}

Graphs are finite, may have parallel edges, and have at least one edge.
We assume that they are loopless, since a loop can be deleted and later
given any permitted value. We do not assume connectedness, since the
components of a graph can be treated separately. For standard graph
terminology we refer to Diestel~\cite{diestel2017graph}.

Let $D$ be an orientation of a finite graph $G$, and let $A$ be an abelian
group. A map $f\colon E(G)\to A$ is a \defin{flow} if
\begin{equation}\label{eq:kcl}
 \sum_{e\in E_D^+(v)}f(e)=\sum_{e\in E_D^-(v)}f(e)
 \qquad(v\in V(G)),
\end{equation}
where $E_D^+(v)$ and $E_D^-(v)$ are the sets of edges directed out of and
into $v$, respectively. Every flow vanishes on every bridge, by the cut
equation~\cite[Section~6.1]{diestel2017graph}. A flow is
\defin{nowhere-zero} if $f(e)\ne0$ for every edge.
A \defin{nowhere-zero $k$-flow} is an integer flow
with edge values in $\{\pm1,\ldots,\pm(k-1)\}$.
Reversing an edge and
negating its value preserves~\eqref{eq:kcl}. The existence of a flow
with values in a symmetric set therefore does not depend on the chosen
orientation.

Let $\|\cdot\|$ be a norm on $\RR^d$, and let $r\ge2$. An
\defin{$(r,d)$-nowhere-zero flow}, with respect to this norm, is an
$\RR^d$-valued flow satisfying $1\le\|f(e)\|\le r-1$ for every $e\in E(G)$.
We write
\[
 \varphi_{d,\|\cdot\|}(G)
 =\inf\{r\ge2:G\text{ admits such a flow}\},
\]
with $\inf\varnothing=+\infty$. By compactness the infimum is attained
whenever it is finite. In dimension one every norm is a positive multiple
of the absolute value, so after rescaling
$\varphi_{1,\|\cdot\|}(G)$ is the usual \defin{circular flow number}
$\varphi_c(G)$. A \defin{circular $r$-flow} is a real flow with values
in $[1,r-1]$ for some orientation of $G$.

The extreme case $r=2$ is the one in which all edge values lie on the
unit sphere
\[
 \SSS^{d-1}_{\|\cdot\|}=\{x\in\RR^d:\|x\|=1\}.
\]
We call such a flow a \defin{unit-sphere flow}. Since the infimum is
attained, $G$ has a unit-sphere flow precisely when
$\varphi_{d,\|\cdot\|}(G)=2$.

Finally, for a set $X$ in a real vector space, an \defin{$X$-flow} is a
flow taking all its values in $X$ for some orientation of $G$. Here $X$
need not be symmetric.

\subsection{Results and related work}

Thomassen~\cite{thom2} studied flows with values in a prescribed set,
including unit vectors in Euclidean space. Mattiolo, Mazzuoccolo,
Rajn\'ik, and Tabarelli introduced the Euclidean multidimensional flow
number~\cite{NZF} and related it to oriented cycle double
covers~\cite{GeometricFlows}. G\'aborik, Kurz, Mazzuoccolo, Rajn\'ik,
and Rieg~\cite{ManhattanChebyshevFlows} studied the Manhattan and
Chebyshev norms, and Li, Li, Luo, and Su~\cite{LLLS2026} considered
the standard $\ell_p$ norms. We allow any norm on $\RR^d$.

\begin{table}[htbp]
\centering
\captionsetup{position=above,font=normalsize,labelfont=normalfont,skip=10pt}
\caption{Summary of results, with $\varphi=\varphi_{d,\|\cdot\|}(G)$.
The last row gives the minimum size of a single antipodally closed set
of unit vectors for the entire graph class.}\label{tab:results}
\hypersetup{linkcolor=black}
\setlength{\tabcolsep}{6pt}
\renewcommand{\arraystretch}{1.24}
\rowcolors{2}{gray!30}{white}
\resizebox{\textwidth}{!}{%
\begin{tabular}{lcccc}
\hline
\textbf{Graph class} & Dim. & Unit ball & Conclusion & Reference \\
\hline
Petersen graph & $d=3$ & any & $\varphi=2$, coplanar spokes & \Cref{thm:petersen} \\
Bridgeless & $d\ge2$ & any & $\varphi_{d,\|\cdot\|}\le3$ & \Cref{thm:uniform-arbitrary-norm-three} \\
Nowhere-zero $3$-flow & $d\ge2$ & any & $\varphi=2$ & \Cref{thm:Z3-to-any-norm-S1} \\
Cubic & $d=2$ & not a parallelogram & $\varphi=2\Leftrightarrow$ bipartite & \hyperref[thm:plane]{\Cref*{thm:plane}\textup{(i)}} \\
Cubic & $d=2$ & parallelogram & $\varphi=2\Leftrightarrow$ $3$-edge-colourable & \hyperref[thm:plane]{\Cref*{thm:plane}\textup{(ii)}} \\
$\Delta(G)\le4$ & $d=2$ & strictly convex & $\varphi=2\Leftrightarrow$ nowhere-zero $3$-flow & \Cref{thm:strict-four} \\
\revision{Planar $G_n$, $n\ge2$} & \revision{$d=2$} & \revision{strictly convex} & \revision{$\varphi_c=3+1/n$, $\varphi>2$} & \revision{\Cref{cor:circular-counterexample}} \\
Nowhere-zero $4$-flow & $d\ge3$ & any & minimum of $8$ or $12$ vectors & \Cref{thm:cubic-unit-sphere} \\
\hline
\end{tabular}%
}
\end{table}

Jain~\cite{Ja07} conjectured that every bridgeless graph admits a
unit-sphere flow in Euclidean three-space. A recent preprint by the second author gives
a proof of this conjecture~\cite{Ul26,Ul26Lean}. For the Chebyshev norm on $\RR^3$ the
corresponding result is due independently to G\'aborik et
al.~\cite[Proposition~10]{ManhattanChebyshevFlows} and Li et
al.~\cite[Theorem~1.7(2)]{LLLS2026}. The question for an arbitrary
norm on $\RR^3$ remains open.

Our main result, \Cref{thm:petersen}, answers this question for the
Petersen graph. \revision{Fu, Luo, Tian, and Ye~\cite[Proposition~2.3]{FLTY2026}
construct a unit-sphere flow on the Petersen graph for every standard
$\ell_p$ norm on $\RR^3$. For every norm we can choose the flow so
that the five spoke values span a plane.} The Euclidean construction consists of a regular
pentagon and a regular pentagram in parallel planes
\cite[Figure~1]{GeometricFlows}. For a general norm we allow the
directions of the five spokes and their common plane to vary. We use
the cyclic symmetry of the graph to compute a Brouwer degree modulo
five. The proof occupies \Cref{sec:petersen} and uses the planar
classification from \Cref{sec:S-sphere}.

In the plane, a cycle in a cubic graph with a unit-sphere flow gives a
closed walk of the same length in the unit-distance graph of the unit
circle. A theorem of Brass~\cite{Brass1996} implies that this auxiliary
graph is bipartite unless the unit ball is a parallelogram. The
remaining case is the Chebyshev characterization of G\'aborik et
al.~\cite[Theorem~19]{ManhattanChebyshevFlows}. For strictly convex
norms, we extend the result of Li et al.~\cite[Theorem~1.5]{LLLSCircle}
on graphs of maximum degree at most four. \revision{For every $n\ge2$ we
construct a simple planar graph $G_n$ of maximum degree four with
$\varphi_c(G_n)=3+1/n$. This gives counterexamples to the conjecture
of Li et al.~\cite[Conjecture~5.3]{LLLS2026} on circular flows.
Fu et al.~\cite[Theorem~4.1]{FLTY2026} disprove the same conjecture
using alternating double wheels of unbounded maximum degree.}

For graphs with a nowhere-zero $4$-flow, four equilateral points
supply at most twelve unit vectors by the oriented cycle double cover
construction. In \Cref{sec:four} we prove a converse. A fixed
antipodally closed set works for all such graphs if and only if it
works for $K_4$. This determines exactly when eight vectors suffice
and when twelve are necessary.

We begin in \Cref{sec:rdflows} with the bound
$\varphi_{d,\|\cdot\|}(G)\le3$ for bridgeless graphs. We extend the
$\ell_p$ bound of Li et al.~\cite[Theorem~1.7(1)]{LLLS2026} by
expressing their choice of vectors in terms of an equilateral triangle.
\Cref{tab:results} summarizes the results, and \Cref{sec:questions}
collects three open questions.

\smallskip\noindent\emph{Infinite graphs.}
Miraftab and Moghadamzadeh~\cite[Theorem~5]{MR3621723} developed a
theory of flows on infinite graphs in which conservation holds across
every finite cut. Their compactness theorem extends
\Cref{thm:uniform-arbitrary-norm-three,thm:Z3-to-any-norm-S1,cor:four-flow-unit-sphere}
to this setting. Indeed, a finite family of finite cuts gives a finite
quotient by contracting each nonempty intersection of chosen sides of
the cuts and deleting loops. Such a quotient preserves bridgelessness,
and a nowhere-zero integer flow descends to it because its vertex cuts
are finite. The permitted sets of vectors are compact and can be fixed
independently of the quotient.

\section{A uniform bound for arbitrary norms}\label{sec:rdflows}

\begin{thm}
\label{thm:uniform-arbitrary-norm-three}
Let $G$ be a bridgeless graph, let $d\ge2$, and let $\|\cdot\|$ be any
norm on $\RR^d$.
Then $\varphi_{d,\|\cdot\|}(G)\le3$.

\end{thm}

The Manhattan and Chebyshev cases were proved in
\cite[Proposition~9]{ManhattanChebyshevFlows}, and the standard
$\ell_p$ cases in \cite[Theorem~1.7(1)]{LLLS2026}. The
combinatorial ingredient, due to Li, Li, Luo, and
Su~\cite[Lemma~2.4]{LLLS2026}, produces a flow on $G$ whose values are
certain fixed combinations of three vectors $a,b,c$ of our choice. The
geometric ingredient is the only fact about the norm that we need. Every
normed plane contains a triangle whose three sides have norm one.

\begin{lem}[{\cite[Proposition~33]{MinkowskiSurvey}}]
\label{lem:normed-plane-triangle}
Let $u$ be a unit vector in a normed plane. In each open half-plane
bounded by $\RR u$ there is a vector $v$ such that $\|u\|=\|v\|=\|u-v\|=1$.
\end{lem}

We first consider graphs that have a nowhere-zero $3$-flow. They show in the
simplest case how a flow can be written in terms of vectors that are
chosen later.

For an assignment $x$ of real numbers to the edges of a fixed orientation
$D$, let $\partial x(v)$ denote the left-hand side of \eqref{eq:kcl}
minus the right-hand side. We call it the net outflow of $x$ at $v$.
Thus $x$ is a flow if and only if $\partial x=0$. Let
$\zeta=e^{2\pi i/3}$ and $R_3=\{1,\zeta,\zeta^2\}\subset\CC$. The
following equivalence is due to Thomassen. The last assertion follows
by taking the real and imaginary parts of the flow equation for an
$R_3$-flow.

\begin{lem}[{\cite[Proposition~1]{thom2}}]
\label{lem:thomassen-r3}
A graph admits a nowhere-zero $3$-flow if and only if it admits an
$R_3$-flow.
Moreover, an orientation of a graph with a nowhere-zero $3$-flow
can be chosen so that its edges split into three possibly empty
classes whose indicator functions have identical net outflows at
every vertex.
\end{lem}

Write $x_1,x_2,x_3$ for the three indicator functions in
\Cref{lem:thomassen-r3}. Since $\partial x_1=\partial x_2=\partial x_3$,
any combination of them whose coefficients sum to zero is a flow. For
arbitrary vectors $a,b$ this gives the flow
\begin{equation}\label{eq:three-classes}
        a x_1+b x_2-(a+b)x_3,
\end{equation}
which is the vector substitution
of~\cite[Lemma~2.2\textup{(2)} and the subsequent remark]{LLLS2026}.
Taking $a=1$ and $b=\zeta$ gives an $R_3$-flow.

For arbitrary bridgeless graphs, the starting point is Seymour's theorem.

\begin{lem}[\cite{DBLP:journals/jct/Seymour81a}]
\label{lem:6flow}
Every bridgeless graph has a nowhere-zero $6$-flow.
Equivalently, it has a $\ZZ/2\ZZ$-flow and a $\ZZ/3\ZZ$-flow whose
supports together cover all edges.
\end{lem}

For the product form of \Cref{lem:6flow}, see
\cite[p.~132]{DBLP:journals/jct/Seymour81a}.
The two supports are used in the following construction.
We now cite a result by Li, Li, Luo, and Su.
\begin{lem}[{~\cite[Lemma~2.4]{LLLS2026}}]
\label{lem:universal-vector-set}
Let $G$ be a bridgeless graph, let $d\ge2$, and let $a,b,c\in\RR^d$.
Then $G$ admits an orientation and a flow with values in
\[
 \Omega(a,b,c)=
 \{a,b,a+b,c,a+c,a-c,b+c,b-c,a+b+c,a+b-c\}.
\]
\end{lem}

It remains to choose $a$, $b$, and $c$ so that all ten vectors in
$\Omega(a,b,c)$ have norm between $1$ and $2$.
We now are ready to prove \Cref{thm:uniform-arbitrary-norm-three}.

\begin{proof}[Proof of \Cref{thm:uniform-arbitrary-norm-three}]
Work in a two-dimensional subspace with the restricted norm. By
\Cref{lem:normed-plane-triangle}, choose $u,v$ such that
$\|u\|=\|v\|=\|u-v\|=1$.
We invoke \Cref{lem:universal-vector-set} with $a=-u-v, b=v$, and $c=u-v$.
The ten vectors of $\Omega(a,b,c)$ are then
\begin{align*}
 a&=-(u+v), & a+b&=-u, & a+c&=-2v, & b+c&=u, & a+b+c&=-v,\\
 b&=v, & c&=u-v, & a-c&=-2u, & b-c&=2v-u, & a+b-c&=-(2u-v).
\end{align*}
Up to sign, every flow value therefore belongs to
$\{u,v,u-v,u+v,2u,2v,2u-v,2v-u\}$.
The first three vectors have norm one, and $\|2u\|=\|2v\|=2$.
Since $u+v=2u-(u-v)$ and $2u-v=u+(u-v)$, the triangle inequality gives
\begin{align*}
  1=2\|u\|-\|u-v\|&\le\|u+v\|\le\|u\|+\|v\|=2,\\
  1=2\|u\|-\|v\|&\le\|2u-v\|\le\|u\|+\|u-v\|=2.
\end{align*}
Interchanging $u$ and $v$ gives the same bounds for $2v-u$.
Thus every edge value has norm between $1$ and $2$.
\end{proof}

For the standard $\ell_p$ norm, take $s=(2^p-1)^{1/p}$ if $p<\infty$
and $s=2$ if $p=\infty$. The choice $u=(1/2,s/2)$ and $v=(-1/2,s/2)$
gives $a=(0,-s)$, $b=(-1/2,s/2)$, and $c=(1,0)$, precisely the vectors
of Li et al.~\cite[Table~1]{LLLS2026}. The proof above uses only the
three unit lengths of the triangle $0,u,v$.

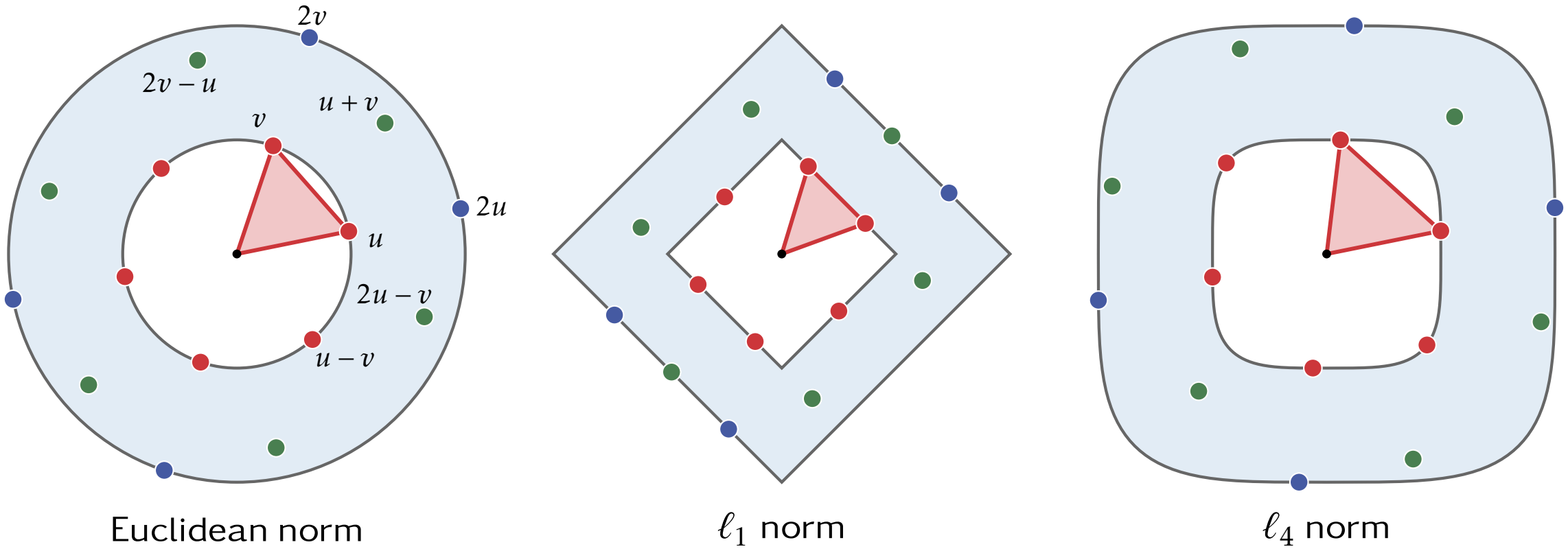
\begin{figure}[htbp]
\centering
\begin{tikzpicture}
 \newcommand{\annuluspoints}{%
  \fill[flowB!28] (0,0)--(\ux,\uy)--(\vx,\vy)--cycle;
  \draw[flowB,line width=1.1pt] (0,0)--(\ux,\uy)--(\vx,\vy)--cycle;
  \foreach \s in {1,-1}{
   \foreach \p/\q in {1/1,2/-1,-1/2}
    {\node[dot=flowC] at ({\s*(\p*\ux+\q*\vx)},{\s*(\p*\uy+\q*\vy)}) {};}
   \foreach \p/\q in {2/0,0/2}
    {\node[dot=flowA] at ({\s*(\p*\ux+\q*\vx)},{\s*(\p*\uy+\q*\vy)}) {};}
   \foreach \p/\q in {1/0,0/1,1/-1}
    {\node[dot=flowB] at ({\s*(\p*\ux+\q*\vx)},{\s*(\p*\uy+\q*\vy)}) {};}}
  \fill[ink] (0,0) circle (1.1pt);}
 \tikzset{ring/.style={fill=shadeblue!13,draw=ink!60,thick,even odd rule}}
 \begin{scope}[shift={(-5.25,0)},scale=1.1]
  \def\ux{.9801}\def\uy{.1987}\def\vx{.3180}\def\vy{.9481}
  \draw[ring] (0,0) circle (2) (0,0) circle (1);
  \annuluspoints
  \node[tag] at (1.22,.12) {$u$}; \node[tag] at (.2,1.17) {$v$};
  \node[tag] at (.98,1.32) {$u+v$}; \node[tag,right] at (2.03,.42) {$2u$};
  \node[tag,above] at (.66,1.95) {$2v$}; \node[tag] at (1.38,-.35) {$2u-v$};
  \node[tag] at (-.5,1.5) {$2v-u$}; \node[tag] at (.95,-.93) {$u-v$};
 \end{scope}
 \begin{scope}[scale=1.1]
  \def\ux{.7326}\def\uy{.2674}\def\vx{.2326}\def\vy{.7674}
  \draw[ring] (2,0)--(0,2)--(-2,0)--(0,-2)--cycle (1,0)--(0,1)--(-1,0)--(0,-1)--cycle;
  \annuluspoints
 \end{scope}
 \begin{scope}[shift={(5.25,0)},scale=1.1]
  \def\ux{.9996}\def\uy{.2026}\def\vx{.1210}\def\vy{.9999}
  \path[ring] \foreach \r in {2,1}{
    plot[domain=0:90,samples=31] ({\r*sqrt(cos(\x))},{\r*sqrt(sin(\x))})
    -- plot[domain=0:90,samples=31] ({-\r*sqrt(sin(\x))},{\r*sqrt(cos(\x))})
    -- plot[domain=0:90,samples=31] ({-\r*sqrt(cos(\x))},{-\r*sqrt(sin(\x))})
    -- plot[domain=0:90,samples=31] ({\r*sqrt(sin(\x))},{-\r*sqrt(cos(\x))}) -- cycle};
  \annuluspoints
 \end{scope}
 \node[ptitle] at (-5.25,-2.65) {Euclidean norm};
 \node[ptitle] at (0,-2.65) {$\ell_1$ norm};
 \node[ptitle] at (5.25,-2.65) {$\ell_4$ norm};
\end{tikzpicture}
\caption{The proof of \Cref{thm:uniform-arbitrary-norm-three} for three
norms. The shaded ring is the set $1\le\|x\|\le2$. The equilateral triangle
$0,u,v$ is red. Its sides give the values of norm one (red points). The
values $u+v$, $2u-v$, $2v-u$ are green, the values $2u,2v$ are blue, and
negatives have the same colour. All of them stay in the ring.}
\label{fig:annulus}
\end{figure}

\Cref{fig:annulus} shows these vectors for three different norms. The
recipe is the same each time, and only the triangle changes.

\section{Unit-sphere flows in normed planes}\label{sec:S-sphere}

We now ask when all edge values can have norm exactly one. In dimension
one the answer is classical. Every norm is a positive multiple of the
absolute value, so a unit-sphere flow is the same as a nowhere-zero
$2$-flow. Such a flow exists exactly when all vertex degrees are
even~\cite[Proposition~6.4.1]{diestel2017graph}.

\subsection{Cubic graphs}

The following observation is an immediate consequence of
\cite[Lemma~2.2(2)]{LLLS2026} and \Cref{lem:normed-plane-triangle}.
For standard $\ell_p$ norms it is \cite[Corollary~1.12(1)]{LLLS2026}.
\revision{For $\ell_p^2$, Fu et al.~\cite[proof of Theorem~3.3]{FLTY2026}
use the same three-vector construction in their characterization
of graphs admitting a nowhere-zero $3$-flow.}

\begin{prop}\label{thm:Z3-to-any-norm-S1}
If $G$ admits a nowhere-zero $3$-flow, then it admits a unit-sphere flow
for every norm on $\RR^d$ and every $d\ge2$.
\end{prop}

\begin{figure}[htbp]
\centering
\begin{tikzpicture}
 \begin{scope}[shift={(-3.6,-1.25)},scale=2.35]
  \coordinate (o) at (0,0); \coordinate (u) at (1.1,.12); \coordinate (v) at (.38,1.06);
  \fill[shadeink!5] (o)--(u)--(v)--cycle;
  \draw[flowA,line width=1.7pt,mid] (o)--node[below right=1pt,font=\small]{$u$}(u);
  \draw[flowC,line width=1.7pt,mid] (u)--node[above right=1pt,font=\small]{$v-u$}(v);
  \draw[flowB,line width=1.7pt,mid] (v)--node[above left=1pt,font=\small]{$-v$}(o);
  \foreach \p in {o,u,v} \node[dot,minimum size=6pt] at (\p) {};
  \node[tag,below left] at (o) {$0$};
 \end{scope}
 \begin{scope}[shift={(3,0)}]
  \foreach \x/\y [count=\i from 0] in {-1/-1,1/-1,1/1,-1/1}{
    \coordinate (I\i) at ({.68*\x},{.68*\y}); \coordinate (O\i) at ({1.62*\x},{1.62*\y});}
  \draw[flowA,line width=1.7pt,mid] (O0)--(O1); \draw[flowA,line width=1.7pt,mid] (O2)--(O3);
  \draw[flowA,line width=1.7pt,mid] (I1)--(I0); \draw[flowA,line width=1.7pt,mid] (I3)--(I2);
  \draw[flowB,line width=1.7pt,mid] (O2)--(O1); \draw[flowB,line width=1.7pt,mid] (O0)--(O3);
  \draw[flowB,line width=1.7pt,mid] (I1)--(I2); \draw[flowB,line width=1.7pt,mid] (I3)--(I0);
  \draw[flowC,line width=1.7pt,mid] (O0)--(I0); \draw[flowC,line width=1.7pt,mid] (O2)--(I2);
  \draw[flowC,line width=1.7pt,mid] (I1)--(O1); \draw[flowC,line width=1.7pt,mid] (I3)--(O3);
  \foreach \p in {O0,O2,I1,I3} \node[dot,minimum size=7pt] at (\p) {};
  \foreach \p in {O1,O3,I0,I2} \node[hollow,minimum size=6pt] at (\p) {};
 \end{scope}
\end{tikzpicture}
\caption{From an equilateral triangle to a unit-sphere flow. On the left,
the oriented sides $u$, $v-u$, $-v$ of the triangle have norm one and sum to
zero. On the right, a bipartite cubic graph with a $3$-edge-colouring. All
edges are directed from filled to hollow vertices and carry the side of their
colour, so the three values at each vertex sum to zero.}\label{fig:three}
\end{figure}
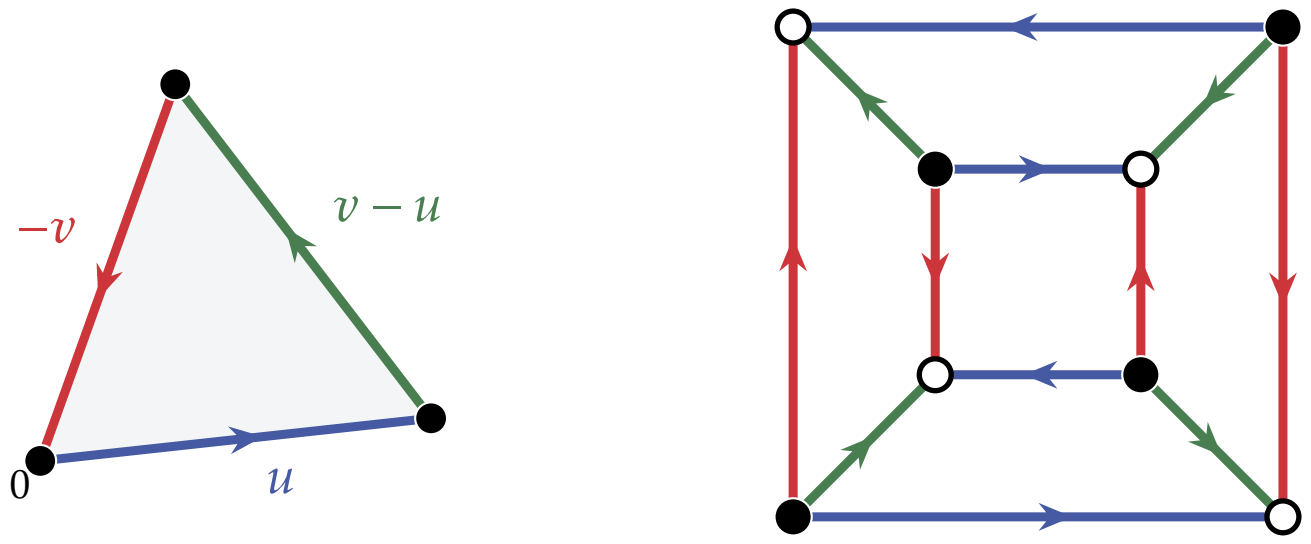

\begin{proof}
Let $0,u,v$ be a unit equilateral triangle in a two-dimensional subspace,
as in \Cref{lem:normed-plane-triangle}. Taking $a=u$ and $b=-v$ in
\eqref{eq:three-classes} gives a flow with values
$u,-v,v-u$~\cite[Lemma~2.2(2)]{LLLS2026}, and all three have norm one, see \Cref{fig:three}.
\end{proof}

For cubic graphs the converse holds in the Euclidean plane
\cite[Proposition~1]{thom2}. With the Chebyshev norm the condition is
$3$-edge-colourability~\cite[Theorem~19]{ManhattanChebyshevFlows}.
We show that these are the only two possibilities.

\begin{thm}\label{thm:plane}
Let $G$ be a cubic graph and let $B$ be the closed unit ball of a
norm on $\RR^2$.
\begin{enumerate}[label=\textup{(\roman*)}]
\item If $B$ is not a parallelogram, then $G$ admits a unit-sphere
flow if and only if $G$ is bipartite, equivalently, if and only if
$G$ admits a nowhere-zero $3$-flow.
\item If $B$ is a parallelogram, then $G$ admits a unit-sphere flow
if and only if $G$ is $3$-edge-colourable.
\end{enumerate}
\end{thm}

\begin{figure}[htbp]
\centering
\begin{tikzpicture}
 \begin{scope}[shift={(-3.7,0)}]
  \foreach \i in {1,...,6} \coordinate (c\i) at ({60*\i-30}:1.25);
  \foreach \i/\k/\c in {1/2/flowA,2/3/flowB,3/4/flowA,4/5/flowB,5/6/flowA,6/1/flowB}
   {\draw[\c,line width=1.8pt,mid] (c\i)--(c\k);
    \node[font=\small,text=\c!85!black] at ({60*\i}:.7) {$x_\i$};}
  \foreach \i [evaluate=\i as \h using {int(mod(\i,5))}] in {1,...,6}{
   \draw[ink!55,line width=1.2pt] (c\i)--({60*\i-30}:1.98);
   \node[dot,minimum size=6pt] at (c\i) {};}
 \end{scope}
 \draw[ink!70,thick,->] (-1.05,0)--(.75,0);
 \begin{scope}[shift={(3.3,0)},scale=1.6]
  \draw[ball] (0,0) circle (1);
  \draw[ink!55,line width=1.2pt] (15:1)--(75:1)--(135:1)--(195:1)--(255:1)--(315:1)--cycle;
  \foreach \i/\c in {1/flowA,2/flowB,3/flowA,4/flowB,5/flowA,6/flowB}{
   \draw[\c!35] (0,0)--({60*\i-45}:1);
   \node[dot=\c,minimum size=7pt] at ({60*\i-45}:1) {};
   \node[font=\small,text=\c!85!black] at ({60*\i-45}:1.22) {$x_\i$};}
  \fill[ink] (0,0) circle (.9pt);
 \end{scope}
\end{tikzpicture}
\caption{A cycle of $G$ and the corresponding closed walk in $\Gamma$. The
values on the third edges (grey, left) are, up to sign, the sides
$x_i-x_{i+1}$ (grey, right), so consecutive values are at distance one. A
bipartition of $\Gamma$ (blue and red) colours the edges of the cycle
alternately.}\label{fig:walk}
\end{figure}
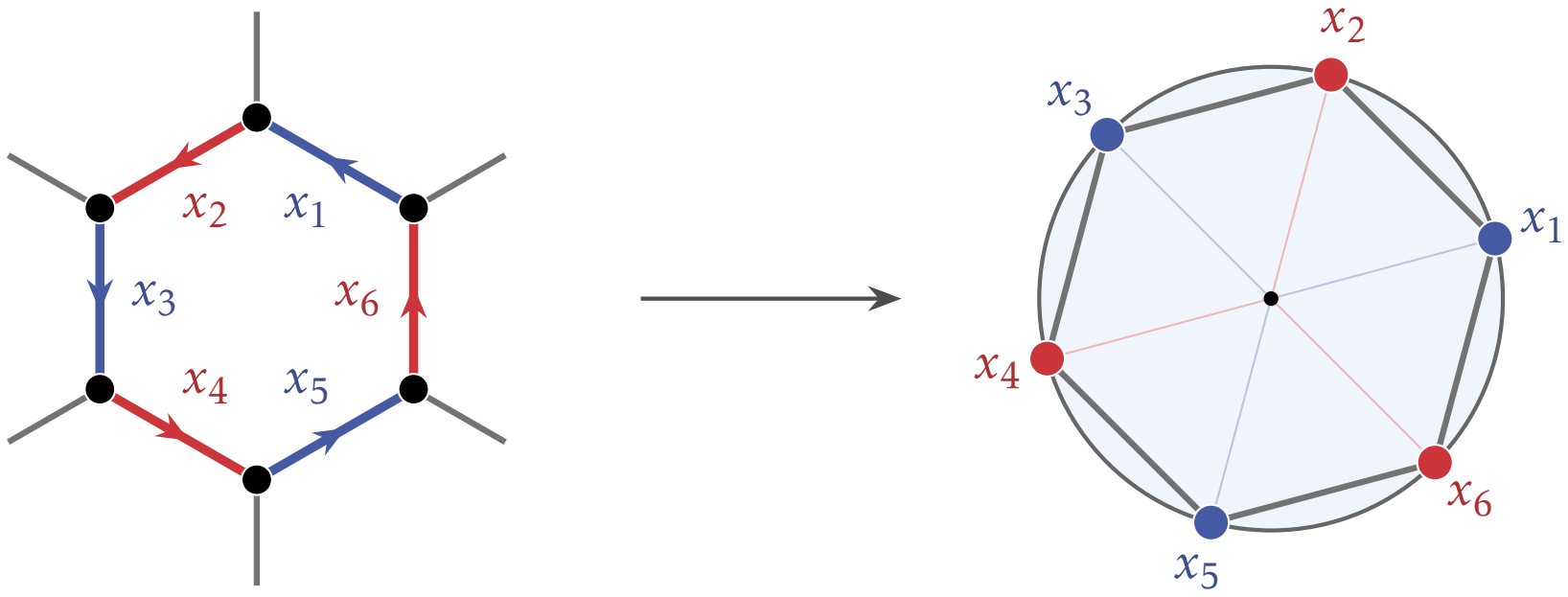

We use the cycle argument of Mattiolo et al.~\cite[Section~2]{OddGirth}
in a normed plane.
Write $S=\partial B$, and let $\Gamma$ be the graph on $S$ in which two
points are adjacent when their distance is one. We call $\Gamma$ the
\defin{unit-distance graph} of $S$. It arises from flows as follows.
Suppose that a cubic graph $G$ has a unit-sphere flow. Orient a cycle of
$G$ cyclically, negating the values on the reversed edges, and let
$x_1,\ldots,x_n\in S$ be the resulting values in cyclic order. At the
vertex between two consecutive edges of the cycle, the flow equation
says that $x_i-x_{i+1}$ is, up to sign, the value of the third edge at
this vertex. This value has norm one. Thus $x_1,\ldots,x_n,x_1$ is a
closed walk in $\Gamma$ of length $n$, as in \Cref{fig:walk}.
In particular, if $\Gamma$ is bipartite, every cycle of $G$ is even.

A norm is \defin{strictly convex} if its unit sphere contains no
nontrivial line segment. The next lemma also applies to unit circles
with flat sides.

\begin{lem}\label{lem:circle}
If $B$ is not a parallelogram, then $\Gamma$ is bipartite and antipodal
points have opposite colours in every proper two-colouring of $\Gamma$.
If the norm is strictly convex, every component of $\Gamma$ is a six-cycle.
\end{lem}

\begin{proof}
By a theorem of Brass~\cite{Brass1996}, in the form stated by
Swanepoel~\cite[Theorem~11]{Swanepoel2018}, the unit circle of a
normed plane whose unit ball is not a parallelogram admits an angular
measure of total mass $2\pi$ for which each angle of every equilateral
triangle has measure $\pi/3$. Let $\theta(x)$ denote the angular
measure from a fixed ray to the ray through $x$, taken in the positive
direction modulo $2\pi$. If $xy$ is an edge of $\Gamma$, then $0,x,y$
form an equilateral triangle. 
Hence we obtain  $\theta(y)-\theta(x)\equiv\pm\pi/3\pmod{2\pi}$.
On a closed walk the sum of the signs is a multiple of six. This sum
has the same parity as the length of the walk, so every closed walk
has even length. Thus $\Gamma$ is bipartite.
Each $x\in S$ has a neighbour $y$ by \Cref{lem:normed-plane-triangle}.
The points
\[
 x,\quad y,\quad y-x,\quad -x,\quad -y,\quad x-y
\]
form a six-cycle in $\Gamma$, called a \defin{unit hexagon}
\cite[Proposition~34]{MinkowskiSurvey}. They are distinct because $x$
and $y$ are linearly independent. Antipodal points are three steps
apart on this cycle, so they have opposite colours.

If the norm is strictly convex, $S$ and $x+S$ intersect in at most two
points~\cite[Proposition~14(7)]{MinkowskiSurvey}. Their intersection
is the neighbourhood of $x$ in $\Gamma$ and already contains $y$ and
$x-y$. Thus every vertex has degree two, and each unit hexagon is a
component.
\end{proof}

\revision{For $1<p<\infty$, Fu et al.~\cite[Lemma~4.3]{FLTY2026}
give an equivalent formulation of the six-cycle property in $\ell_p^2$.
For each unit vector $u$ there is a unique unordered pair of unit vectors
$\{v,w\}$ with $u+v+w=0$. The six vertices of the component containing
$u$ are then $\pm u,\pm v,\pm w$.}

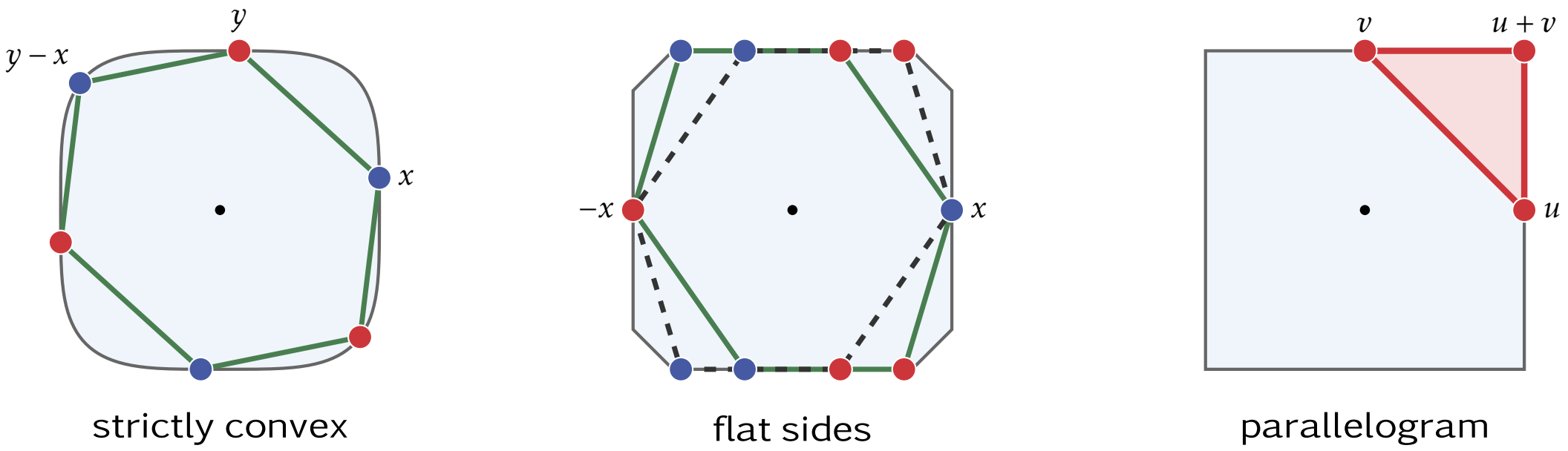
\begin{figure}[htbp]
\centering
\begin{tikzpicture}
 \begin{scope}[shift={(-5.1,0)},scale=1.42]
  \draw[ball] plot[domain=0:90,samples=31] ({sqrt(cos(\x))},{sqrt(sin(\x))})
    -- plot[domain=0:90,samples=31] ({-sqrt(sin(\x))},{sqrt(cos(\x))})
    -- plot[domain=0:90,samples=31] ({-sqrt(cos(\x))},{-sqrt(sin(\x))})
    -- plot[domain=0:90,samples=31] ({sqrt(sin(\x))},{-sqrt(cos(\x))}) -- cycle;
  \draw[flowC,line width=1.3pt] (.9996,.2026)--(.1210,.9999)--(-.8786,.7973)
     --(-.9996,-.2026)--(-.1210,-.9999)--(.8786,-.7973)--cycle;
  \foreach \x/\y in {.9996/.2026,-.8786/.7973,-.1210/-.9999} \node[dot=flowA,minimum size=6pt] at (\x,\y) {};
  \foreach \x/\y in {.1210/.9999,-.9996/-.2026,.8786/-.7973} \node[dot=flowB,minimum size=6pt] at (\x,\y) {};
  \node[tag,right=3pt] at (.9996,.2026) {$x$}; \node[tag,above=3pt] at (.121,1) {$y$};
  \node[tag,above left=1pt] at (-.8786,.7973) {$y-x$};
  \fill[ink] (0,0) circle (.9pt);
 \end{scope}
 \begin{scope}[scale=1.42]
  \draw[ball] (.75,1)--(-.75,1)--(-1,.75)--(-1,-.75)--(-.75,-1)--(.75,-1)--(1,-.75)--(1,.75)--cycle;
  \draw[flowC,line width=1.3pt] (1,0)--(.3,1)--(-.7,1)--(-1,0)--(-.3,-1)--(.7,-1)--cycle;
  \draw[ink!80,dashed,line width=1.3pt] (1,0)--(.7,1)--(-.3,1)--(-1,0)--(-.7,-1)--(.3,-1)--cycle;
  \foreach \x/\y in {1/0,-.7/1,-.3/-1,-.3/1,-.7/-1} \node[dot=flowA,minimum size=6pt] at (\x,\y) {};
  \foreach \x/\y in {-1/0,.3/1,.7/-1,.7/1,.3/-1} \node[dot=flowB,minimum size=6pt] at (\x,\y) {};
  \node[tag,right=3pt] at (1,0) {$x$}; \node[tag,left=3pt] at (-1,0) {$-x$};
  \fill[ink] (0,0) circle (.9pt);
 \end{scope}
 \begin{scope}[shift={(5.1,0)},scale=1.42]
  \draw[ball] (-1,-1) rectangle (1,1);
  \fill[accent!16] (1,0)--(1,1)--(0,1)--cycle;
  \draw[accent,line width=1.6pt] (1,0)--(1,1)--(0,1)--cycle;
  \foreach \x/\y in {1/0,1/1,0/1} \node[dot=accent,minimum size=6pt] at (\x,\y) {};
  \node[tag,right=3pt] at (1,0) {$u$}; \node[tag,above=3pt] at (0,1) {$v$};
  \node[tag,above=3pt] at (1,1) {$u+v$};
  \fill[ink] (0,0) circle (.9pt);
 \end{scope}
 \node[ptitle] at (-5.1,-1.95) {strictly convex};
 \node[ptitle] at (0,-1.95) {flat sides};
 \node[ptitle] at (5.1,-1.95) {parallelogram};
\end{tikzpicture}
\caption{Unit hexagons. For the strictly convex $\ell_4$ norm (left) distinct
hexagons are disjoint. On a truncated square (middle) the solid and dashed
hexagons share the antipodal pair $\{x,-x\}$, and their blue and red
colourings agree there. On the square (right) the points $u$, $v$, and $u+v$ are
pairwise at distance one, so $\Gamma$ is not bipartite.}\label{fig:hex}
\end{figure}

\Cref{fig:hex} illustrates how two unit hexagons can meet when the
circle has flat sides.

\begin{proof}[Proof of \Cref{thm:plane}]
(i) Suppose that $B$ is not a parallelogram and that $G$ has a
unit-sphere flow. As in \Cref{fig:walk}, every cycle of $G$ gives a
closed walk of the same length in $\Gamma$. By \Cref{lem:circle} all such walks
have even length, so $G$ is bipartite. Conversely, a cubic graph is
bipartite if and only if it admits a nowhere-zero
$3$-flow~\cite[Proposition~6.4.2]{diestel2017graph}, and then
\Cref{thm:Z3-to-any-norm-S1} gives a unit-sphere flow.

(ii) If $B$ is a parallelogram, a linear change of coordinates
takes it to $[-1,1]^2$ and preserves the flow equations. The assertion
now follows from the Chebyshev characterization
\cite[Theorem~19]{ManhattanChebyshevFlows}.
\end{proof}

The three perfect matchings of $K_4$ give a $3$-edge-colouring,
and $K_4$ contains a triangle. Hence \Cref{thm:plane} gives the
assertion about $K_4$ in the introduction.

\begin{cor}\label{cor:span}
The edge values of every unit-sphere flow on a cubic graph without a
$3$-edge-colouring span a space of dimension at least three.
\end{cor}

\begin{proof}
Three signed unit vectors in a line cannot sum to zero, so the span is
not a line. If it were a plane, its restricted norm would give one of the
two cases of \Cref{thm:plane}. In case~(ii) the graph is
$3$-edge-colourable. In case~(i) it is bipartite, and hence
$3$-edge-colourable by K\H{o}nig's line colouring theorem.
\end{proof}

\subsection{Graphs of maximum degree at most four}

At a vertex of degree four we need one more geometric fact. In a
strictly convex normed plane, four unit vectors with sum zero form two
antipodal pairs. This allows us to extend the Euclidean result of Li
et al.~\cite[Theorem~1.5]{LLLSCircle}.

\begin{thm}\label{thm:strict-four}
Let $G$ be a graph of maximum degree at most four. For every strictly
convex norm on $\RR^2$, the graph $G$ has a unit-sphere flow if and
only if it has a nowhere-zero $3$-flow.
\end{thm}

\begin{proof}
One implication follows from \Cref{thm:Z3-to-any-norm-S1}. Conversely,
suppose that $G$ has a unit-sphere flow $F$ for a strictly convex norm.
By \Cref{lem:circle} the unit-distance graph of the unit circle $S$
has a proper two-colouring
$\lambda\colon S\to\{1,-1\}\subseteq\ZZ/3\ZZ$ with
$\lambda(-u)=-\lambda(u)$. We show that $\lambda\circ F$ is a flow.

At each vertex write all incident vectors outwards, negating incoming
values. The resulting vectors sum to zero. A vertex of degree one is
impossible, and at a vertex of degree two the two colours cancel.
At a vertex of degree three, let the vectors be $u,v,w$. Since
$\|u-(-v)\|=\|w\|=1$, the colours of $u$ and $-v$ are opposite, so
$\lambda(u)=\lambda(v)$. By symmetry all three colours agree and
their sum is zero modulo three.

At a vertex of degree four, write $s=u+v=-w-t$. If $s=0$, the vectors
form two antipodal pairs. Otherwise $u,v,-w,-t$ all belong to
$S\cap(s+S)$, which has at most two points by strict
convexity~\cite[Proposition~14(7)]{MinkowskiSurvey}. Two pairs chosen
from at most two distinct points have the same sum only if they agree
up to order, counting multiplicities. Thus $u,v$ are $-w,-t$ in
some order. Again the colours sum to zero.

This gives a nowhere-zero $\ZZ/3\ZZ$-flow and hence a nowhere-zero
integer $3$-flow by Tutte's theorem~\cite[Theorem~6.3.3]{diestel2017graph}.
\end{proof}

\begingroup
\revisioncolour
\subsection{Planar counterexamples of maximum degree four}
\endgroup

Li et al.~\cite[Conjecture~5.3]{LLLS2026} conjectured that there are a
strictly increasing function $f\colon[0,1]\to[2,+\infty]$ and a strictly
decreasing function $g\colon[0,1]\to[1,2]$ such that, for every
$\varepsilon\in[0,1]$, a circular $(3+\varepsilon)$-flow on $G$ implies
\[
 \varphi_{2,\|\cdot\|_p}(G)=2
 \qquad\text{for }1\le p\le g(\varepsilon)
 \quad\text{and for } f(\varepsilon)\le p\le\infty .
\]

\begingroup
\revisioncolour
Fu et al.~\cite[Theorem~4.1]{FLTY2026} disprove this conjecture using
alternating double wheels $AW_{6k+4}$, $k\ge1$. Each wheel admits a
circular $(3+1/(2k+1))$-flow but has no unit-sphere flow in $\ell_p^2$
for $1<p<\infty$. Its two centres have degree $3k+2$.
We show that the conjecture fails even for simple planar graphs of
maximum degree four. We also determine the circular flow number of
each graph in our family.

\begin{cor}\label{cor:circular-counterexample}
For every integer $n\ge2$ there is a simple planar graph $G_n$ on
$4n+2$ vertices with maximum degree four and
\[
                 \varphi_c(G_n)=3+\frac1n .
\]
The graph $G_n$ admits no unit-sphere flow in any strictly convex
normed plane. In particular, $\varphi_{2,\|\cdot\|_p}(G_n)>2$
for every $1<p<\infty$.
\end{cor}

\begin{proof}
Take two disjoint cycles
$C_x=e x_1\cdots x_n e$ and $C_z=f z_1\cdots z_n f$ and add the edge $ef$.
For each $i\in\{1,\ldots,n\}$, add two adjacent vertices $a_i,b_i$ and join
both to $x_i$ and $z_i$. Thus $x_i,a_i,z_i,b_i$ induce a copy of $K_4$
with the edge $x_i z_i$ missing. Draw the cycles as concentric circles
with corresponding vertices on the same ray. Each copy fits in its
own sector between the circles, as in \Cref{fig:counterexample}.
The resulting graph $G_n$ is simple and planar. It has $2(n+1)+2n=4n+2$
vertices. The $x_i$ and $z_i$ have degree four and all other vertices
have degree three.

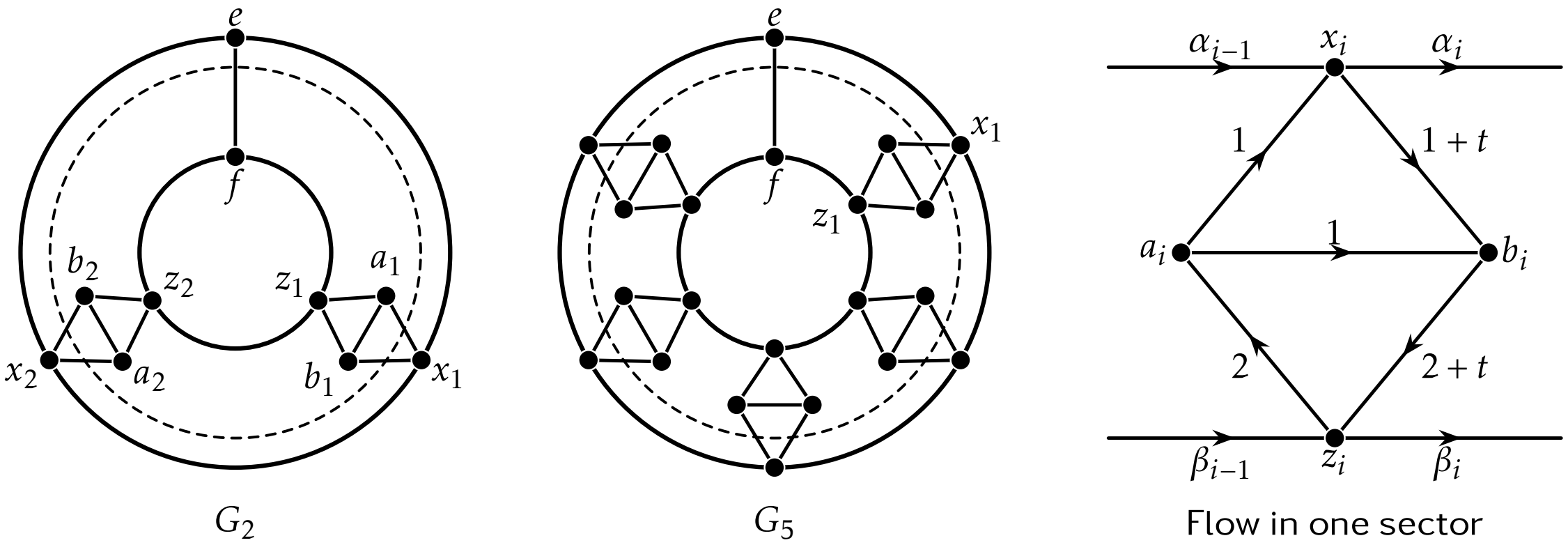
\begin{figure}[htbp]
\centering
\revisioncolour
\captionsetup{font+={revisionink},labelfont+={revisionink}}
\begin{tikzpicture}[
  line cap=round,line join=round,revisiontone,
  every node/.style={text=revisiontone},
  pt/.style={circle,fill=revisiontone,draw=white,line width=.45pt,
    inner sep=0pt,minimum size=5.4pt},
  txt/.style={font=\small,inner sep=1pt},
  diag/.style={draw=revisiontone,line width=.92pt},
  cyc/.style={draw=revisiontone,line width=1.18pt},
  arcval/.style={font=\small,inner sep=1.7pt},
  arr/.style={diag,postaction={decorate},decoration={markings,
    mark=at position .56 with {\arrow{Stealth[length=2.15mm,width=1.55mm]}}}},
  panel/.style={font=\small\sffamily,inner sep=1pt}]
  \foreach \n/\pos in {2/0,5/5.12}{
    \begin{scope}[xshift=\pos cm]
      \draw[cyc] (0,0) circle (2.04) (0,0) circle (.91);
      \draw[diag] (90:2.04)--(90:.91);
      \draw[draw=revisiontone,line width=.73pt,dash pattern=on 2.5pt off 2.2pt]
           (0,0) circle (1.76);
      \node[pt] at (90:2.04) {};
      \node[pt] at (90:.91) {};
      \node[txt,above=2pt] at (90:2.04) {$e$};
      \node[txt,below=2pt] at (90:.91) {$f$};
      \foreach \i in {1,...,\n}{
        \pgfmathsetmacro{\ang}{90-360*\i/(\n+1)}
        \begin{scope}[rotate=\ang]
          \coordinate (X) at (2.04,0);
          \coordinate (Z) at (.91,0);
          \coordinate (A) at (1.445,.36);
          \coordinate (B) at (1.445,-.36);
          \draw[diag] (X)--(A)--(Z)--(B)--cycle (A)--(B);
          \foreach \v in {A,B,X,Z}{\node[pt] at (\v) {};}
        \end{scope}
        \ifnum\n=2
          \node[txt] at (\ang:2.34) {$x_{\i}$};
          \node[txt] at (\ang:.61) {$z_{\i}$};
          \node[txt] at ({\ang+26}:1.445) {$a_{\i}$};
          \node[txt] at ({\ang-26}:1.445) {$b_{\i}$};
        \else
          \ifnum\i=1
            \node[txt] at (\ang:2.34) {$x_1$};
            \node[txt] at (\ang:.59) {$z_1$};
          \fi
        \fi
      }
      \node[panel] at (0,-2.56) {$G_{\n}$};
    \end{scope}}
  \begin{scope}[xshift=10.44cm]
    \coordinate (A) at (-1.46,0);
    \coordinate (B) at (1.46,0);
    \coordinate (X) at (0,1.76);
    \coordinate (Z) at (0,-1.76);
    \draw[arr] (-2.15,1.76)--node[arcval,above]{$\alpha_{i-1}$}(X);
    \draw[arr] (X)--node[arcval,above]{$\alpha_i$}(2.15,1.76);
    \draw[arr] (-2.15,-1.76)--node[arcval,below]{$\beta_{i-1}$}(Z);
    \draw[arr] (Z)--node[arcval,below]{$\beta_i$}(2.15,-1.76);
    \draw[arr] (A)--node[arcval,above left]{$1$}(X);
    \draw[arr] (X)--node[arcval,above right]{$1+t$}(B);
    \draw[arr] (B)--node[arcval,below right]{$2+t$}(Z);
    \draw[arr] (Z)--node[arcval,below left]{$2$}(A);
    \draw[arr] (A)--node[arcval,above]{$1$}(B);
    \foreach \v in {A,B,X,Z}{\node[pt] at (\v) {};}
    \node[txt,above=2pt] at (X) {$x_i$};
    \node[txt,below=2pt] at (Z) {$z_i$};
    \node[txt,left=2pt] at (A) {$a_i$};
    \node[txt,right=2pt] at (B) {$b_i$};
    \node[panel] at (0,-2.56) {Flow in one sector};
  \end{scope}
\end{tikzpicture}
\caption{The graphs $G_2$ and $G_5$ and the flow in one sector of $G_n$.
The dashed circle crosses the $2n+1$ edges of the cut of $V(C_x)$.
On the right, $t=1/n$, $\alpha_j=2-jt$ and $\beta_j=1+jt$.
Each sector transfers $t$ from the outer cycle to the inner cycle.}
\label{fig:counterexample}
\end{figure}

\emph{Upper bound.}
Put $t=1/n$. Direct the edge $ef$ from $f$ to $e$ and give it value $1$.
Orient the two cycles in the orders displayed above. Number the edges
of each cycle from $0$ to $n$, starting with $ex_1$ and $fz_1$,
respectively. Give edge $j$ of $C_x$ value $\alpha_j=2-jt$ and
edge $j$ of $C_z$ value $\beta_j=1+jt$.

In each sector direct the edges and assign the values shown on the
right of \Cref{fig:counterexample}. At $a_i$ the incoming value $2$
splits into $1+1$, and at $b_i$ the incoming values $1$ and $1+t$
sum to $2+t$. The sector takes $(1+t)-1=t$ from $x_i$ and delivers
$(2+t)-2=t$ to $z_i$. This balances the two cycles since
$\alpha_{i-1}-\alpha_i=\beta_i-\beta_{i-1}=t$.
Finally, $\alpha_0-\alpha_n=\beta_n-\beta_0=1$, so the edge $fe$
balances $e$ and $f$. All values lie in $[1,2+t]$, giving
$\varphi_c(G_n)\le3+1/n$.

\emph{Lower bound.}
Suppose that $G_n$ has a circular $r$-flow for some $r<3+1/n$.
We may assume $r\ge3$, since increasing $r$ preserves feasibility.
Write $r=3+\delta$, where $0\le\delta<1/n$.
At each cubic vertex, take the three outward signed values modulo $r$,
choosing their representatives in $[1,r-1]$. Their sum is a positive
multiple of $r$ less than $3r$, hence either $r$ or $2r$.
If the sum is $r$, all three representatives lie in $[1,1+\delta]$.
If the sum is $2r$, replacing each representative $s$ by $r-s$ reduces
to the first case, so all three lie in $[2,2+\delta]$.
These intervals are disjoint. Since the outward values of an edge
at its ends are negatives of each other modulo $r$, adjacent cubic
vertices use different intervals.

Consider the cut of $V(C_x)=\{e,x_1,\ldots,x_n\}$.
Since $a_i$ and $b_i$ are adjacent cubic vertices, the outward values
on $x_i a_i$ and $x_i b_i$ are congruent, in some order, to $s$ and
$-s'$ with $s,s'\in[1,1+\delta]$. Their sum is therefore congruent
to a number in $[-\delta,\delta]$.
The $n$ pairs together therefore contribute a sum congruent to a number
in $[-n\delta,n\delta]$. By conservation across the cut, the value
on the only remaining edge $fe$ is within $n\delta<1$ of a multiple
of $r$. This is impossible for a value in $[1,r-1]$.
Hence $\varphi_c(G_n)=3+1/n$.

Since $\varphi_c(G_n)>3$, the graph $G_n$ has no nowhere-zero
$3$-flow. Now \Cref{thm:strict-four} excludes a unit-sphere flow
in every strictly convex normed plane. For $1<p<\infty$, the norm on $\ell_p^2$
is strictly convex. Since the infimum defining the flow number is
attained, $\varphi_{2,\|\cdot\|_p}(G_n)>2$.
\end{proof}

For each $n\ge2$, take $\varepsilon=1/n$ in the conjecture.
Since $g(1/n)>g(1)\ge1$, the conjecture would give a unit-sphere flow
on $G_n$ in $\ell_p^2$ for $1<p\le g(1/n)$, contrary to
\Cref{cor:circular-counterexample}.
\endgroup

\section{The minimum number of unit vectors for nowhere-zero \texorpdfstring{$4$}{4}-flows}\label{sec:four}

Fix a norm on $\RR^d$, where $d\ge3$. How small can we make a single
set of unit vectors that supports a flow on every graph with a
nowhere-zero $4$-flow? We require the set to be \defin{antipodally
closed}, so that with every vector $u$ it contains $-u$. This makes
the choice of orientation immaterial. We first recall how four points
at pairwise distance one give such a set. We then show that every
admissible set must contain the differences of four such points.

\subsection{The construction from an oriented cycle double cover}

We need the following consequence of Petty's theorem. See
also~\cite[Theorem~1.1]{Kob13}.

\begin{lem}[{\cite[Theorem~4]{Petty}}]
\label{lem:petty}
Every real normed space of dimension at least three contains four
points at pairwise distance one.
\end{lem}

To assign the differences of these points to edges, we use oriented cycle double
covers with the standard even-subgraph convention
\cite[pp.~377--378]{GeometricFlows}. An \defin{even subgraph} is a subgraph
in which every vertex has even degree. It may be disconnected.
An \defin{Eulerian orientation} of such a subgraph has equal indegree
and outdegree at every vertex.

\begin{defn}\label{defn:ocdc}
An \defin{oriented $k$-cycle double cover} of $G$ is an indexed family
\[
 \Ccal=(O_1(C_1),\ldots,O_k(C_k))
\]
of even subgraphs with Eulerian orientations such that every edge belongs
to exactly two members, and these members direct it oppositely.
Members may be disconnected or empty, and repetitions are permitted.
\end{defn}

Here $k$ counts the indexed even subgraphs. Relative to a fixed
orientation $D$ of $G$, denote by $\epsilon_i$ the signed indicator
of the $i$th member. Its value is zero outside $C_i$, and is $1$ or
$-1$ according as $O_i$ agrees or disagrees with $D$ on an edge
of $C_i$. Each $\epsilon_i$ is an integer flow. Given points
$p_1,\ldots,p_k$ in a real vector space, the point assignment
of Mattiolo et al.~\cite[Theorem~2.2]{GeometricFlows} gives the flow
(see also Li et al.~\cite[Theorem~4.1]{LLLS2026})
\begin{equation}\label{eq:points}
          F(e)=\sum_{i=1}^k\epsilon_i(e)p_i .
\end{equation}
On an edge shared by $C_i$ and $C_j$ we have $F(e)=\pm(p_i-p_j)$. Hence
$F$ is a unit-sphere flow as soon as $\|p_i-p_j\|=1$ whenever $C_i$ and
$C_j$ share an edge. The remaining distances are arbitrary.

A graph admits a nowhere-zero $3$-flow if and only if it admits an
oriented $3$-cycle double cover~\cite[Corollary~5]{GeometricFlows}.
Assigning the vertices of a unit equilateral triangle to its three
members gives the construction of \Cref{thm:Z3-to-any-norm-S1}.
For four points we use the following characterization.

\begin{lem}[{\cite[Lemma~3.6]{FourOCDC}}]
\label{lem:four-ocdc}
The following conditions on $G$ are equivalent.
\begin{enumerate}[label=\textup{(\roman*)}]
\item $G$ has a nowhere-zero $4$-flow.
\item Two even subgraphs cover $E(G)$.
\item $G$ has an oriented $4$-cycle double cover.
\end{enumerate}
\end{lem}

For the equivalence of \textup{(i)} and \textup{(ii)} and the
equivalence with $3$-edge-colourability in the cubic case, see
\cite[Proposition~6.4.5]{diestel2017graph}.

\subsection{Testing the set on \texorpdfstring{$K_4$}{K4}}

For a set $P$ of points put
$D(P)=\{p-q:p,q\in P,\ p\ne q\}$. We call $P$ \defin{unit equilateral}
if its distinct points are at pairwise distance one.

\begin{thm}\label{thm:cubic-unit-sphere}
Let $X$ be a finite-dimensional real normed space of dimension at least
three, and let $\mathcal P$ be an antipodally closed set of unit
vectors in $X$. The following are equivalent.
\begin{enumerate}[label=\textup{(\roman*)}]
\item Every graph with a nowhere-zero $4$-flow admits a $\mathcal P$-flow.
\item The graph $K_4$ admits a $\mathcal P$-flow.
\item There is a unit equilateral set $P$ of four points in $X$ with
$D(P)\subseteq\mathcal P$.
\end{enumerate}
The minimum cardinality of such a set $\mathcal P$ is eight if some
two-dimensional subspace of $X$ has a parallelogram as its unit ball,
and twelve otherwise.
\end{thm}

\begin{proof}
\textup{(i)} implies \textup{(ii)} because $K_4$ has a nowhere-zero
$4$-flow. For \textup{(ii)}~$\Rightarrow$~\textup{(iii)}, take a
$\mathcal P$-flow on $K_4$. Orient a triangle cyclically and the other
three edges towards the fourth vertex, negating values when reversing
edges. If the values around the triangle are $a,b,c$ in cyclic order,
then conservation forces the other values to be $c-a,a-b,b-c$.
Thus $P=\{0,a,b,c\}$ is unit equilateral and $\mathcal P$ contains
all of $D(P)$ by antipodal closure.

For \textup{(iii)}~$\Rightarrow$~\textup{(i)}, translate the points so that
\begin{equation}\label{eq:equilateral}
 P=\{p_1,p_2,p_3,p_4\},\qquad p_4=0,\qquad
 \|p_i-p_j\|=1 \quad(1\le i<j\le4).
\end{equation}
By \Cref{lem:four-ocdc} a graph with a nowhere-zero $4$-flow has an
oriented $4$-cycle double cover. Assign $p_i$ to its $i$th member.
By \eqref{eq:points} each edge receives a value in
$D(P)\subseteq\mathcal P$. This is the point assignment
of~\cite[Theorem~4.1]{LLLS2026} with $k=4$ and $\ell=1$.

It remains to minimize $|D(P)|$. By \Cref{lem:petty} a unit equilateral
set of four points exists, and it has at most twelve nonzero ordered
differences. Suppose that two different ordered pairs give the same
nonzero difference. The pairs must have four distinct endpoints,
since no three equilateral points are collinear. The four points then
form a parallelogram. Its two side vectors and two diagonals are
distinct up to sign, so $|D(P)|=8$. Moreover, the plane spanned by
$P$ after translation has a parallelogram as its unit ball by
\cite[Proposition~37]{MinkowskiSurvey}. In the absence of such a plane
all twelve differences are therefore distinct.

Conversely, a plane with a parallelogram unit ball is linearly
isometric to $\ell_\infty^2$. In this plane the four points of
$\{0,1\}^2$ are unit equilateral and their nonzero ordered differences
are the eight nonzero vectors of $\{-1,0,1\}^2$.
\end{proof}

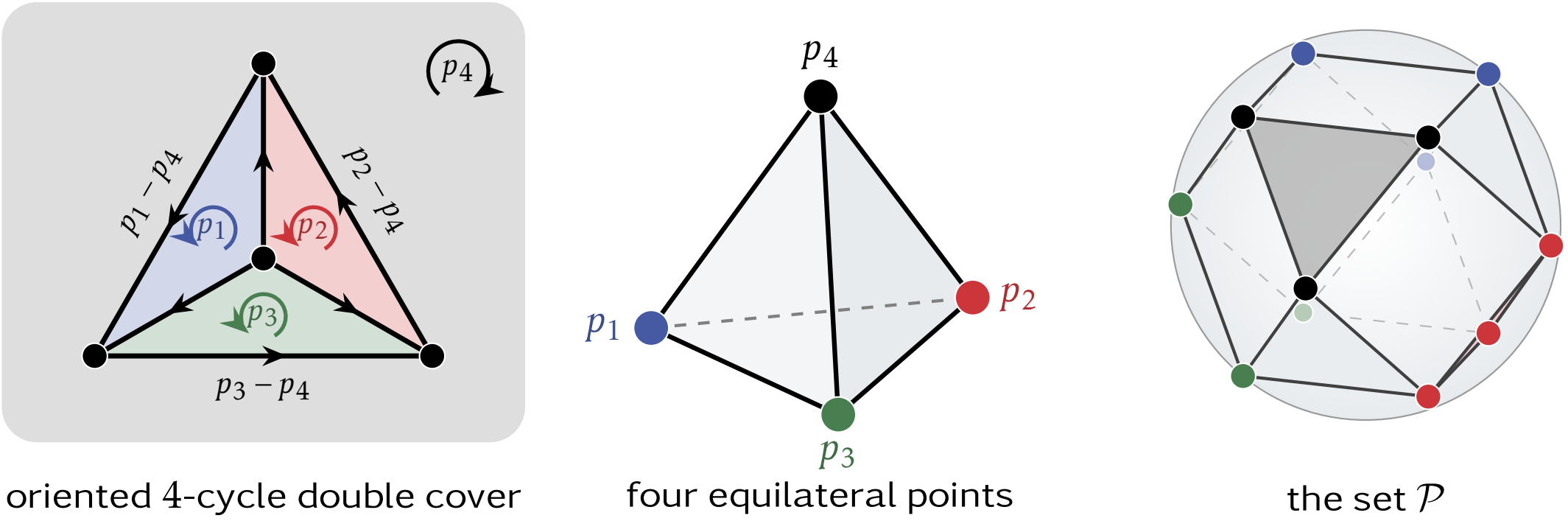
\begin{figure}[htbp]
\centering
\begin{tikzpicture}
 \begin{scope}[shift={(-5,-.2)}]
  \coordinate (O) at (0,0); \coordinate (T) at (90:1.75);
  \coordinate (L) at (210:1.75); \coordinate (R) at (330:1.75);
  \fill[flowD!13,rounded corners=9pt] (-2.35,-1.65) rectangle (2.35,2.3);
  \fill[white] (T)--(L)--(R)--cycle;
  \fill[flowA!24] (O)--(T)--(L)--cycle;
  \fill[flowB!24] (O)--(R)--(T)--cycle;
  \fill[flowC!24] (O)--(L)--(R)--cycle;
  \foreach \t/\c/\n in {150/flowA/1,30/flowB/2,270/flowC/3}{
   \draw[\c,->,line width=1pt] ($(\t:.52)+(-60:.2)$) arc(-60:230:.2);
   \node[font=\scriptsize,text=\c!80!black] at (\t:.52) {$p_\n$};}
  \draw[flowD,->,line width=1pt] ($(1.75,1.68)+(230:.27)$) arc(230:-60:.27);
  \node[font=\scriptsize,text=flowD] at (1.75,1.68) {$p_4$};
  \draw[ink,line width=1.3pt,mid] (O)--(T); \draw[ink,line width=1.3pt,mid] (O)--(R);
  \draw[ink,line width=1.3pt,mid] (O)--(L); \draw[ink,line width=1.3pt,mid] (T)--(L);
  \draw[ink,line width=1.3pt,mid] (R)--(T); \draw[ink,line width=1.3pt,mid] (L)--(R);
  \node[tag,rotate=60] at (149:1.17) {$p_1-p_4$};
  \node[tag,below] at (0,-1.02) {$p_3-p_4$};
  \node[tag,rotate=-60] at (31:1.17) {$p_2-p_4$};
  \foreach \p in {O,T,L,R} \node[dot,minimum size=6.5pt] at (\p) {};
 \end{scope}
 \begin{scope}[shift={(-.1,-.95)},scale=1.05]
  \coordinate (p1) at (-1.35,.12); \coordinate (p2) at (1.4,.38);
  \coordinate (p3) at (.25,-.62); \coordinate (p4) at (.1,2.1);
  \fill[shadeink!5] (p1)--(p3)--(p2)--(p4)--cycle; \fill[shadeink!10] (p3)--(p2)--(p4)--cycle;
  \draw[ink!50,dashed,thick] (p1)--(p2);
  \draw[ink,line width=1.2pt] (p1)--(p3)--(p2)--(p4)--cycle (p3)--(p4);
  \foreach \n/\c/\a in {1/flowA/left,2/flowB/right,3/flowC/below,4/flowD/above}
   {\node[dot=\c,minimum size=9pt] at (p\n) {}; \node[\a=3pt,font=\small,text=\c!85!black] at (p\n) {$p_\n$};}
 \end{scope}
 \begin{scope}[shift={(4.9,.1)},scale=1.75]
  \shade[inner color=white,outer color=shadeink!10] (0,0) circle (1);
  \draw[ink!40] (0,0) circle (1);
  \draw[ink!28,dashed] (-0.3210,-0.4490)--(0.3090,0.3253);
  \draw[ink!28,dashed] (0.6300,-0.5547)--(0.3090,0.3253);
  \draw[ink!28,dashed] (-0.3210,-0.4490)--(0.6300,-0.5547);
  \draw[ink!28,dashed] (0.3090,0.3253)--(-0.3210,0.8799);
  \draw[ink!28,dashed] (-0.3210,-0.4490)--(-0.9511,0.1057);
  \draw[ink!28,dashed] (0.3090,0.3253)--(0.6300,0.7743);
  \draw[ink!28,dashed] (-0.3210,-0.4490)--(-0.6300,-0.7743);
  \draw[ink!28,dashed] (-0.9511,0.1057)--(-0.3210,0.8799);
  \fill[shadeink!9] (0.3210,-0.8799)--(-0.6300,-0.7743)--(-0.3090,-0.3253)--cycle;
  \fill[flowB!30,opacity=.8] (0.3210,-0.8799)--(0.9511,-0.1057)--(0.6300,-0.5547)--cycle;
  \fill[shadeink!9] (0.6300,0.7743)--(0.9511,-0.1057)--(0.3210,0.4490)--cycle;
  \fill[flowD!30,opacity=.8] (-0.3090,-0.3253)--(-0.6300,0.5547)--(0.3210,0.4490)--cycle;
  \draw[ink!75,thick] (0.6300,0.7743)--(-0.3210,0.8799);
  \draw[ink!75,thick] (0.6300,-0.5547)--(0.9511,-0.1057);
  \draw[ink!75,thick] (-0.9511,0.1057)--(-0.6300,-0.7743);
  \draw[ink!75,thick] (0.6300,-0.5547)--(0.3210,-0.8799);
  \draw[ink!75,thick] (-0.6300,0.5547)--(-0.3210,0.8799);
  \draw[ink!75,thick] (0.9511,-0.1057)--(0.6300,0.7743);
  \draw[ink!75,thick] (-0.6300,0.5547)--(-0.9511,0.1057);
  \draw[ink!75,thick] (-0.6300,-0.7743)--(0.3210,-0.8799);
  \draw[ink!75,thick] (0.9511,-0.1057)--(0.3210,-0.8799);
  \draw[ink!75,thick] (0.3210,0.4490)--(0.6300,0.7743);
  \draw[ink!75,thick] (-0.3090,-0.3253)--(-0.6300,-0.7743);
  \draw[ink!75,thick] (0.3210,0.4490)--(0.9511,-0.1057);
  \draw[ink!75,thick] (-0.3090,-0.3253)--(0.3210,-0.8799);
  \draw[ink!75,thick] (0.3210,0.4490)--(-0.6300,0.5547);
  \draw[ink!75,thick] (-0.6300,0.5547)--(-0.3090,-0.3253);
  \draw[ink!75,thick] (0.3210,0.4490)--(-0.3090,-0.3253);
  \node[dot=flowA!40,minimum size=5pt] at (0.3090,0.3253) {};
  \node[dot=flowC!40,minimum size=5pt] at (-0.3210,-0.4490) {};
  \node[dot=flowB,minimum size=6.5pt] at (0.6300,-0.5547) {};
  \node[dot=flowA,minimum size=6.5pt] at (-0.3210,0.8799) {};
  \node[dot=flowC,minimum size=6.5pt] at (-0.9511,0.1057) {};
  \node[dot=flowA,minimum size=6.5pt] at (0.6300,0.7743) {};
  \node[dot=flowC,minimum size=6.5pt] at (-0.6300,-0.7743) {};
  \node[dot=flowB,minimum size=6.5pt] at (0.9511,-0.1057) {};
  \node[dot=flowB,minimum size=6.5pt] at (0.3210,-0.8799) {};
  \node[dot=flowD,minimum size=6.5pt] at (-0.6300,0.5547) {};
  \node[dot=flowD,minimum size=6.5pt] at (0.3210,0.4490) {};
  \node[dot=flowD,minimum size=6.5pt] at (-0.3090,-0.3253) {};
 \end{scope}
 \node[ptitle] at (-5,-2.35) {oriented $4$-cycle double cover};
 \node[ptitle] at (0,-2.35) {four equilateral points};
 \node[ptitle] at (4.9,-2.35) {the set $\mathcal P$};
\end{tikzpicture}
\caption{The construction in \Cref{thm:cubic-unit-sphere} for $K_4$. On the left, the
three triangles around the centre and the outer triangle (shaded grey) form an
oriented $4$-cycle double cover, and each edge receives the difference of the
points of its two sides. For example, the edge from the centre to the top
receives $p_1-p_2$. In the middle, the points $p_1,\ldots,p_4$. On the right,
the twelve differences for the Euclidean norm, which are the vertices of a
cuboctahedron. The colour of a point $p_i-p_j$ is that of $p_i$, and points on
the back are faded.}\label{fig:four}
\end{figure}

\Cref{fig:k4,fig:four} illustrate the cases of eight and twelve vectors,
respectively. The existence of a unit-sphere flow follows already from
the cover construction and Petty's theorem. For standard $\ell_p$ norms
see Li et al.~\cite[Corollary~1.12(2)]{LLLS2026}.
\revision{For cubic graphs, Fu et al.~\cite[Corollary~2.2(ii)]{FLTY2026}
also deduce this special case from strong $K_4$-colourings.}

\begin{cor}\label{cor:four-flow-unit-sphere}
If $G$ admits a nowhere-zero $4$-flow, then it admits a unit-sphere flow
for every norm on $\RR^d$ and every $d\ge3$. In particular, this holds
for every $3$-edge-colourable cubic graph.
\end{cor}

The construction also follows from Thomassen's tetrahedral
directions~\cite[Proposition~3]{thom2} or from the strong homomorphism
property of Hu\v{s}ek and \v{S}\'amal~\cite[Theorem~16]{HusekSamal}
for $\ZZ_2^2$. In the latter construction, label the four group
elements by the four points of $P$. Each nonzero group value gives a
difference of two distinct labels. Their proof also gives the signed
indicator formula below, up to relabelling the four points.

For completeness, we record the formula using Zhang's transformation~\cite[proof of Theorem~13.1.7,
p.~156]{Zhang2012}, which turns two even subgraphs into an oriented
$4$-cycle double cover. Let $A,B$ be the two even subgraphs in
\Cref{lem:four-ocdc}\textup{(ii)}. Write $f_1,f_2,f_3$ for the
signed indicator flows of Eulerian orientations of $A,B,A\triangle B$,
respectively. The resulting oriented $4$-cycle double cover has signed
indicators
\begin{equation}\label{eq:cover-transform}
  \epsilon_4=\frac{f_1+f_2+f_3}{2},\qquad
  \epsilon_i=f_i-\epsilon_4\quad(i=1,2,3).
\end{equation}

\begin{rmk}\label{rmk:three-to-four}
Let $M_1,M_2,M_3$ be the colour classes of a $3$-edge-colouring of a
cubic graph $G$. Taking $A=G-M_1$ and $B=G-M_2$ in Zhang's
transformation gives $A\triangle B=G-M_3$. For the points in
\eqref{eq:equilateral} put $a_i=p_i-(p_1+p_2+p_3)/2$ for $1\le i\le3$.
For $\{i,j,k\}=\{1,2,3\}$ we have $a_i-a_j=p_i-p_j$ and
$a_i+a_j=p_4-p_k$. Thus
\begin{equation}\label{eq:six-norms}
  \|a_i+a_j\|=\|a_i-a_j\|=1\qquad(1\le i<j\le3).
\end{equation}
Substituting \eqref{eq:cover-transform} into \eqref{eq:points}
and using $p_4=0$ gives the flow directly in terms of the signed
indicator flows $f_i$ of the three bichromatic $2$-factors,
\[
  F(e)=\sum_{i=1}^4\epsilon_i(e)p_i
      =\sum_{i=1}^3 f_i(e)a_i\qquad(e\in E(G)).
\]
An edge of colour $k$ lies in exactly two of the three $2$-factors, so
its value is $\pm a_i\pm a_j$ with $\{i,j,k\}=\{1,2,3\}$, and this has
norm one by~\eqref{eq:six-norms}.
\end{rmk}

Every
bridgeless cubic graph with fewer than ten vertices is
$3$-edge-colourable~\cite[Section~6.6]{diestel2017graph}. The Petersen
graph has ten vertices and no $3$-edge-colouring, so it is a smallest
bridgeless cubic graph that the corollary does not cover.

\section{The Petersen graph}\label{sec:petersen}

The Petersen graph has no $3$-edge-colouring and hence no nowhere-zero
$4$-flow~\cite[Proposition~6.4.5 and Section~6.6]{diestel2017graph}, so
\Cref{cor:four-flow-unit-sphere} does not apply to it. By the planar
classification it has no unit-sphere flow in any normed plane either. In
this section we prove that it nevertheless admits a unit-sphere flow for
every norm on $\RR^3$.

Throughout this section the index $j$ runs over $\ZZ/5\ZZ$. Let the
Petersen graph have the vertices $v_j$ and $w_j$ and the edges
$v_jv_{j+1}$, $w_jw_{j+2}$, and $v_jw_j$. The five edges $v_jw_j$ are
its \defin{spokes}.

\begin{thm}\label{thm:petersen}
For every norm on $\RR^3$, the Petersen graph admits a unit-sphere
flow whose five spoke values span a two-dimensional subspace.
\end{thm}

By \Cref{cor:span}, the fifteen edge values of \emph{every} unit-sphere
flow on the Petersen graph in $\RR^3$ span $\RR^3$. The theorem says
that the five spoke values alone can be made coplanar. Their sum is
zero when all spokes are oriented from the outer cycle to the inner
cycle, by conservation across this cut. They cannot lie on a line,
since five vectors in $\{u,-u\}$ with $u\ne0$ cannot sum to zero.
It therefore suffices to find a flow with coplanar spoke values.

\begin{figure}[htbp]
\centering
\begin{tikzpicture}[scale=2.55]
 \newcommand{\pt}[3]{({#2*cos(#1)},{.342*#2*sin(#1)+.940*#3})}
 \shade[inner color=white,outer color=shadeink!13] (0,0) circle (1);
 \draw[ink!55,thick] (0,0) circle (1);
 \fill[flowB!25,opacity=.7] (0,0) ellipse (1 and .342);
 \draw[flowB,thick] (180:1 and .342) arc (180:360:1 and .342);
 \draw[flowB,thick,dashed] (0:1 and .342) arc (0:180:1 and .342);
 \foreach \j in {0,...,4}
   \draw[vec=hue\j,line width=1.4pt] (0,0)--\pt{180+72*\j}{1}{0};
 \fill[ink] (0,0) circle (.6pt);
 \fill[flowA!30,opacity=.55] (0,.940*.5257) ellipse (.8507 and .342*.8507);
 \draw[flowA,thick] (0,.940*.5257) ellipse (.8507 and .342*.8507);
 \foreach \j in {0,...,4}
   \draw[hue\j,line width=1.5pt] \pt{306+72*\j}{.8507}{.5257}--\pt{306+72*(\j-1)}{.8507}{.5257};
 \foreach \j in {0,...,4} \node[dot=flowA,minimum size=5.5pt] at \pt{306+72*\j}{.8507}{.5257} {};
 \fill[flowC!30,opacity=.55] (0,.940*.8507) ellipse (.5257 and .342*.5257);
 \draw[flowC,thick] (0,.940*.8507) ellipse (.5257 and .342*.5257);
 \foreach \j in {0,...,4}
   \draw[hue\j,line width=1.5pt] \pt{162+72*(\j-2)}{.5257}{.8507}--\pt{162+72*\j}{.5257}{.8507};
 \foreach \j in {0,...,4} \node[dot=flowC,minimum size=5.5pt] at \pt{162+72*\j}{.5257}{.8507} {};
 \foreach \y/\x/\c/\s/\t in {.80/.5257/flowC/{pentagram $B_j$}/{inner edges $w_jw_{j+2}$, height $\approx0.851$},
    .494/.8507/flowA/{pentagon $A_j$}/{outer edges $v_jv_{j+1}$, height $\approx0.526$},
    0/1/flowB/{spoke values $C_j$}/{spokes $v_jw_j$, height $0$}}{
   \draw[\c!70,thin] (\x+.03,\y)--(1.22,\y);
   \node[right,align=left,font=\small,text=\c!80!black] at (1.22,\y) {\s\\[-1pt]{\scriptsize\textcolor{ink}{\t}}};}
\end{tikzpicture}
\caption{The Euclidean unit-sphere flow on the Petersen graph. All fifteen
values lie on the unit sphere. The five spoke values lie in a horizontal
plane through the origin. The values on the outer and on the inner
five-cycle form a pentagon and a pentagram in two parallel planes. Sides and
arrows of the same colour are equal as vectors up to sign.}\label{fig:sphere}
\end{figure}
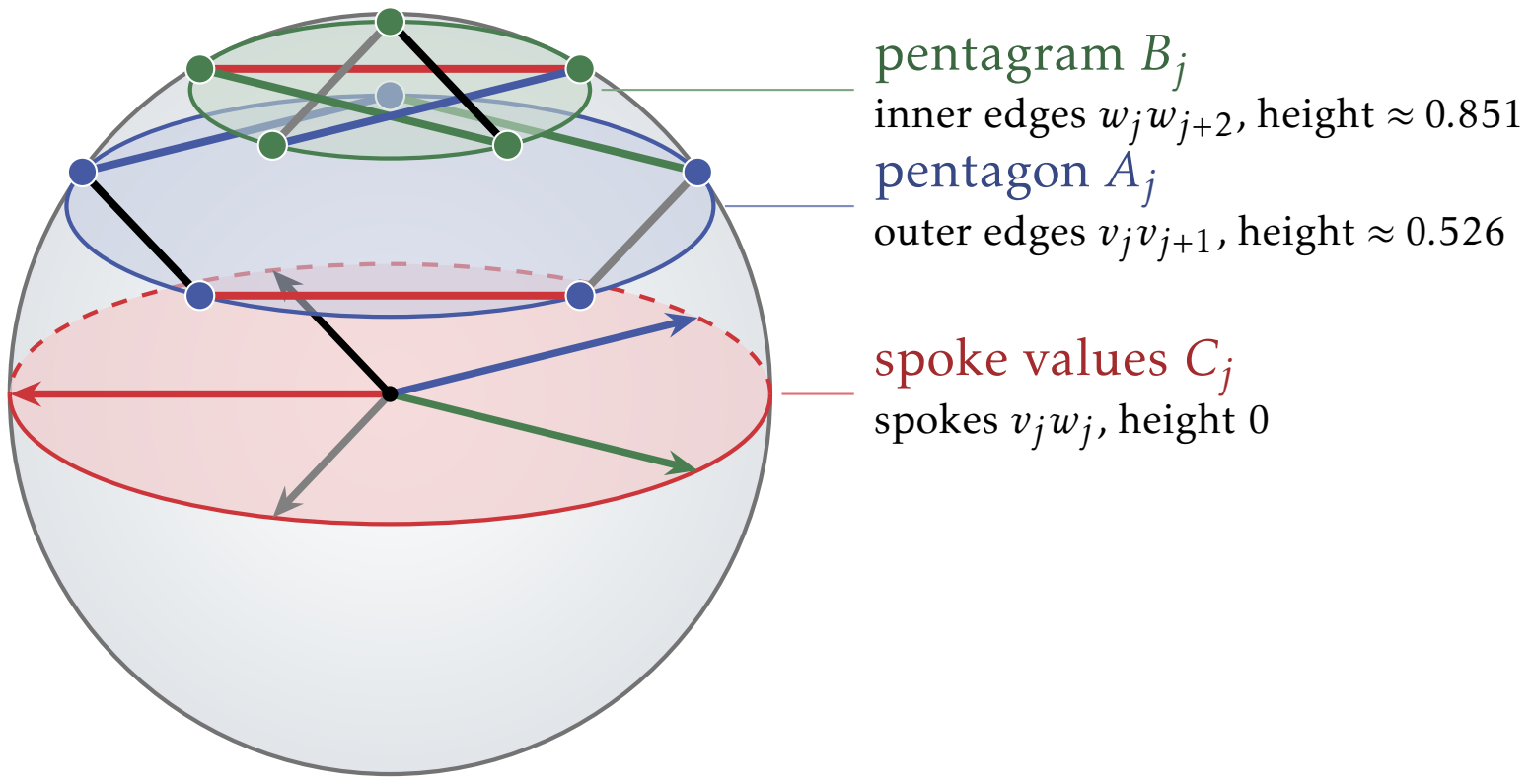

For the Euclidean norm such a flow is well known. Its values on the
five-cycle through the vertices $v_j$ are the vertices of a regular
pentagon, and its values on the five-cycle through the vertices $w_j$ are
the vertices of a regular pentagram. The two polygons have sides of length
one, lie in parallel planes, and are inscribed in the unit sphere. See
\Cref{fig:sphere}. Mattiolo, Mazzuoccolo, Rajn\'ik, and
Tabarelli~\cite[Figure~1]{GeometricFlows} show this flow, and
Houdrouge, Miraftab, and Morin~\cite[Proposition~2]{HMM26}
treat a family of graphs containing the Petersen graph. An invertible
linear change of coordinates gives the same conclusion whenever the
unit ball is an ellipsoid.

\revision{For the standard $\ell_p$ norms, Fu et
al.~\cite[Proposition~2.3 and Figure~1]{FLTY2026} use signed
permutations of a single vector together with the coordinate vectors.
For $1<p<\infty$ they choose the vector by the intermediate value
theorem. Their construction uses the symmetries of the $\ell_p$ unit
ball. Our proof uses the cyclic symmetry of the Petersen graph.}

Another way to obtain a flow in some norms uses an oriented
$5$-cycle double cover of the Petersen graph, as in
Ulyanov~\cite[Section~5.2]{UlyanovCover}. For clarity, abbreviate
$v_j$ by $j$ and $w_j$ by $5+j$, with $0\le j\le4$. Read the following
sequences cyclically.
\[
 \begin{array}{ll}
 O_1=(0,1,6,9,4), & O_2=(1,0,5,8,3,2),\\
 O_3=(1,2,7,5,0,4,3,8,6), & O_4=(2,3,4,9,7),\\
 O_5=(5,7,9,6,8).&
 \end{array}
\]
Each edge occurs once in each direction, so five unit equilateral
points suffice for a unit-sphere flow by \eqref{eq:points}. Such points
exist in every normed space of dimension at least four by
Makeev's theorem~\cite{Makeev}. In dimension three this construction
also gives the spoke condition for the Manhattan and Chebyshev norms.
Indeed, no spoke lies on $O_5$, so it suffices that the first four
points be coplanar. In $\ell_1^3$ take $\pm e_1/2,\pm e_2/2,e_3/2$,
where the $e_i$ are the coordinate vectors. In $\ell_\infty^3$ take
four vertices of a face of $[0,1]^3$ followed by a vertex of the
opposite face. The general argument below requires no assumption
about equilateral sets of five points.

\subsection{The flow equations and the error map}

We first write the flow condition in terms of two closed pentagons. Let $D$
be the orientation of the Petersen graph in which the edges are directed as $v_j\to v_{j+1}$, $w_j\to w_{j+2}$, and $v_j\to w_j$. For a map $f$
from its edge set to $\RR^3$ write
\[
 A_j=f(v_jv_{j+1}),\qquad B_j=f(w_jw_{j+2}),\qquad C_j=f(v_jw_j).
\]

\begin{figure}[htbp]
\centering
\begin{tikzpicture}
 \begin{scope}[shift={(-6.05,0)},scale=.98]
 \foreach \j in {0,...,4}{
   \coordinate (v\j) at ({90+72*\j}:1.5);
   \coordinate (w\j) at ({90+72*\j}:.8);
 }
 \foreach \j in {0,...,4}{
   \pgfmathtruncatemacro{\next}{mod(\j+1,5)}
   \pgfmathtruncatemacro{\across}{mod(\j+2,5)}
   \draw[flowA,line width=1.2pt,mid] (v\j)--(v\next);
   \draw[flowC,line width=1.2pt] (w\j)--(w\across);
   \draw[flowC,line width=1.2pt,-{Stealth[length=2mm,width=1.6mm]}] (w\j)--($(w\j)!.33!(w\across)$);
 }
 \foreach \j in {0,...,4}{
   \draw[hue\j,line width=2pt] (v\j)--(w\j);
   \node[tag] at ({90+72*\j}:1.77) {$v_{\j}$};
   \node[tag] at ({90+72*\j+17}:1.0) {$w_{\j}$};
 }
 \foreach \j in {0,...,4}{\node[dot] at (v\j) {}; \node[dot] at (w\j) {};}
 \end{scope}
 \begin{scope}[shift={(-2.0,0)},scale=1.42]
  \draw[ink!30] (0,0) circle (1);
  \foreach \j in {0,...,4}{
   \draw[vec=hue\j,line width=1.4pt] (0,0)--({180+72*\j}:1);
   \node[tag,text=hue\j!85!black] at ({180+72*\j}:1.19) {$C_{\j}$};}
  \fill[ink] (0,0) circle (1pt);
 \end{scope}
 \begin{scope}[shift={(2.0,0)},scale=1.42]
  \draw[ink!30] (0,0) circle (.8507);
  \fill[flowA!9] (306:.8507)--(18:.8507)--(90:.8507)--(162:.8507)--(234:.8507)--cycle;
  \foreach \j in {0,...,4}
   \draw[vec=hue\j,line width=1.4pt,shorten >=2.5pt] ({306+72*\j}:.8507)--({306+72*(\j-1)}:.8507);
  \foreach \j in {0,...,4}{\node[dot=flowA] at ({306+72*\j}:.8507) {};
   \node[tag,text=flowA!85!black] at ({306+72*\j}:1.08) {$A_{\j}$};}
 \end{scope}
 \begin{scope}[shift={(5.7,0)},scale=1.42]
  \draw[ink!30] (0,0) circle (.5257);
  \foreach \j in {0,...,4}
   \draw[vec=hue\j,line width=1.4pt,shorten >=2.5pt] ({162+72*(\j-2)}:.5257)--({162+72*\j}:.5257);
  \foreach \j in {0,...,4}{\node[dot=flowC] at ({162+72*\j}:.5257) {};
   \node[tag,text=flowC!85!black] at ({162+72*\j}:.76) {$B_{\j}$};}
 \end{scope}
 \node[ptitle] at (-6.05,-2.15) {Petersen graph};
 \node[ptitle] at (-2.0,-2.15) {spokes $C_j$};
 \node[ptitle] at (2.0,-2.15) {$A_{j-1}-A_j=C_j$};
 \node[ptitle] at (5.7,-2.15) {$B_j-B_{j-2}=C_j$};
\end{tikzpicture}
\caption{The flow equations \eqref{eq:petersen-spokes} in the Euclidean case,
seen from above. Each spoke $v_jw_j$ has its own colour. In the three
diagrams on the right, the arrows of that colour represent the same vector
$C_j$ in the star, the pentagon, and the pentagram.}\label{fig:pet}
\end{figure}
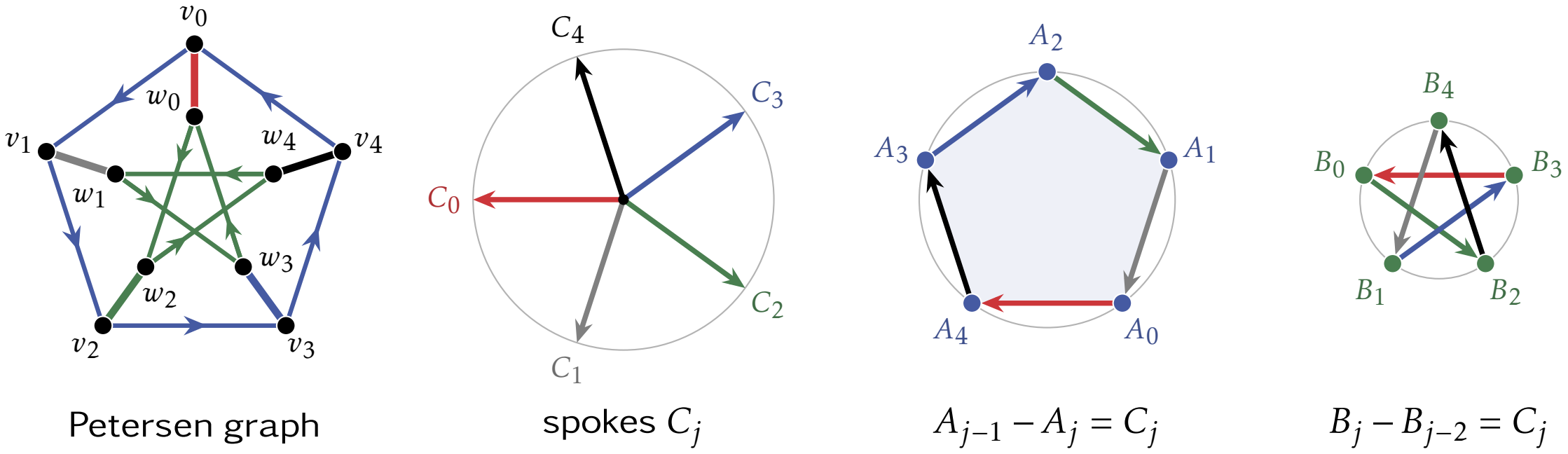

Condition \eqref{eq:kcl} at $v_j$ and at $w_j$ reads
\begin{equation}\label{eq:petersen-spokes}
 A_{j-1}-A_j=C_j=B_j-B_{j-2}.
\end{equation}
These equations have a simple geometric meaning. Regard the $A_j$ and the
$B_j$ as points. Then the five spoke values are, up to sign, the sides of
the closed pentagon $A_0A_1A_2A_3A_4$, and they are also the sides of the
closed pentagon $B_0B_2B_4B_1B_3$, taken in a different order. See
\Cref{fig:pet}. In particular $\sum_jC_j=0$. Conversely, any five vectors
$C_j$ with sum zero determine both pentagons up to translation, and the two
translations are independent. The problem is to choose the $C_j$ and the
translations so that the ten vertices and the five side vectors all lie on
$\SSS^2_{\|\cdot\|}$.

The next lemma uses strict convexity to exclude two kinds of degenerate
solutions. It will keep the zeros of our equations away from the boundary
of the parameter domain. The second part relies on the planar results of
\Cref{sec:S-sphere}.

\begin{lem}\label{lem:petersen-boundary}
Let $\|\cdot\|$ be a strictly convex norm on $\RR^3$, and let $A_j$,
$B_j$, and $C_j$ be vectors of norm one satisfying \eqref{eq:petersen-spokes}.
Suppose that the vectors $C_j$ lie in a two-dimensional subspace $H$.
Then $C_0,\ldots,C_4$ are pairwise distinct, and neither of the planes
$A_0+H$ and $B_0+H$, which contain the two pentagons, passes through
the origin.
\end{lem}

\begin{proof}
If $C_j=C_{j+1}$, then $A_{j-1}-A_j=A_j-A_{j+1}$ by
\eqref{eq:petersen-spokes}, so $A_j$ is the midpoint of $A_{j-1}$ and
$A_{j+1}$. These two vectors are distinct, since their difference is
$2C_j$. This contradicts strict convexity. If $C_j=C_{j+2}$, then in
the same way $B_j$ is the midpoint of the distinct unit vectors
$B_{j-2}$ and $B_{j+2}$. Every nonzero element of $\ZZ/5\ZZ$ is $\pm1$
or $\pm2$, so the $C_j$ are pairwise distinct.

For the second assertion, note that the restricted norm on $H$ is strictly
convex. By \Cref{lem:circle}
the unit-distance graph $\Gamma$ on its unit circle is a disjoint
union of six-cycles and hence has no odd closed walk.

Suppose that the plane $A_0+H$ passes through the origin. Then it
equals $H$, and all the $A_j$ are points of the unit circle of $H$. By
\eqref{eq:petersen-spokes} the sequence $A_0,A_1,A_2,A_3,A_4,A_0$ is a closed
walk of length five in $\Gamma$, which is impossible. The same
argument applies to $B_0+H$ and the sequence
$B_0,B_2,B_4,B_1,B_3,B_0$.
\end{proof}

We now set up the equations. Until the proof of \Cref{thm:petersen} at the
end of this section we fix a strictly convex norm $\|\cdot\|$ on $\RR^3$. For $t\in[0,1]$ let $\|\cdot\|_{(t)}$ be
the norm $\|w\|_{(t)}=(1-t)\,\|w\|_2+t\,\|w\|$ for $w\in\RR^3$.
Thus $\|\cdot\|_{(0)}$ is the Euclidean norm and $\|\cdot\|_{(1)}$ is
the given norm, and each $\|\cdot\|_{(t)}$ is strictly convex. Since
$\|\cdot\|$ has a positive minimum on the Euclidean unit sphere, there
is a number $L>1$ such that
\begin{equation}\label{eq:petersen-radius}
  \|w\|_2<L\qquad\text{whenever }\|w\|_{(t)}=1\text{ for some }
  t\in[0,1].
\end{equation}

Identify $\RR^3$ with $\CC\times\RR$. We call $\CC\times\{0\}$ the
horizontal plane and the second coordinate the height. Put
$\gamma=2\pi/5$ and $\omega=e^{2\pi i/5}$. Let $\Pi$ be the real
vector space of all
\[
 x=(s,a,b,h_A,h_B),\qquad s\in\RR^5,\quad \sum_js_j=0,\qquad
 a,b\in\CC,\qquad h_A,h_B\in\RR ,
\]
which has dimension ten, and let $\cO\subset\Pi$ be the set defined by
\begin{equation}\label{eq:petersen-domain}
  \gamma+s_{j+1}-s_j>0\ \text{ for all }j,\qquad
  |a|<L,\quad |b|<L,\qquad 0<h_A<L,\quad 0<h_B<L .
\end{equation}
The numbers $s_j$ are
angular offsets of the five spokes from the directions of a regular
pentagon, and the inequalities on $s$ say that the angular gaps between
consecutive spokes are positive. The two pentagons will have the centroids
$(a,h_A)$ and $(b,h_B)$. The five gaps
have sum $2\pi$, so the differences $s_{j+1}-s_j$ are bounded on
$\cO$, and so is $s$, since its entries have sum zero. Thus $\cO$ is a
bounded open subset of $\Pi$.

Next we construct from $x$ a candidate flow and measure how far it is from
being a unit-sphere flow. Fix $t\in[0,1]$, a rotation $Q\in\SO$, and
$x\in\Pi$, and define
\[
 \nu_j=\omega^j e^{is_j},\qquad
 c_j=\frac{\nu_j}{\|Q(\nu_j,0)\|_{(t)}},\qquad m=\frac15\sum_j c_j .
\]
Thus $(c_j,0)$ is the horizontal vector in the direction $\nu_j$ whose
image under $Q$ lies on the unit sphere of $\|\cdot\|_{(t)}$. The
numbers $c_j-m$ have sum zero, and each of the steps $j\mapsto j-1$
and $j\mapsto j+2$ runs through all of $\ZZ/5\ZZ$. Hence there are
unique sequences $p=(p_j)$ and $q=(q_j)$ of complex numbers with
$\sum_jp_j=\sum_jq_j=0$ and
\begin{equation}\label{eq:petersen-primitive}
 p_{j-1}-p_j=c_j-m,\qquad q_j-q_{j-2}=c_j-m .
\end{equation}
Subtracting the mean $m$ makes both systems solvable even when the five
spokes do not yet sum to zero. The candidate edge values are thus
$Q(a+p_j,h_A)$, $Q(b+q_j,h_B)$, and $Q(c_j,0)$, and the spokes have norm one
by construction. The errors in the norms of the ten vertices are
\[
 \alpha_j=\|Q(a+p_j,h_A)\|_{(t)}^2-1,\qquad
 \beta_j=\|Q(b+q_j,h_B)\|_{(t)}^2-1 .
\]
Since the cyclic symmetry will act on the errors by a shift of $j$, it is
convenient to replace $\beta=(\beta_j)$ by its Fourier coefficients
\[
 \hb_l=\frac15\sum_j\beta_j\,\omega^{-lj},\qquad l\in\ZZ/5\ZZ .
\]
The identity $\sum_{l=0}^4\omega^{l(j-k)}=5$ for $j=k$ and $0$
otherwise gives $\beta_j=\sum_{l=0}^4\hb_l\omega^{lj}$. Since
$\beta$ is real, $\hb_0$ is real and $\hb_{5-l}=\overline{\hb_l}$.
Thus $\beta$ vanishes precisely when $\hb_0=\hb_1=\hb_2=0$. Let
\[
  Y=\CC\times\RR^5\times\RR\times\CC\times\CC,\qquad
  F_{t,Q}(x)=\bigl(m,\alpha,\hb_0,\hb_1,\hb_2\bigr)\in Y.
\]
Thus $F_{t,Q}$ has twelve real components, two more than there are
parameters. The map
$(t,Q,x)\mapsto F_{t,Q}(x)$ is continuous on
$[0,1]\times\SO\times\Pi$, because the denominators in the definition
of the $c_j$ are positive and $p$ and $q$ depend linearly on the
numbers $c_j-m$. We write $\|\cdot\|_2$ also for the Euclidean norm of
$Y=\RR^{12}$.

The first part of the following lemma says that zeros of $F_{t,Q}$ are the
flows we are looking for. The second part says that they stay inside
$\cO$.

\begin{lem}\label{lem:petersen-zero}
Let $t\in[0,1]$, $Q\in\SO$, and $x\in\overline\cO$ with
$F_{t,Q}(x)=0$.
\begin{enumerate}[label=\textup{(\roman*)}]
\item The vectors $A_j=Q(a+p_j,h_A)$, $B_j=Q(b+q_j,h_B)$, and
$C_j=Q(c_j,0)$ are the edge values of a unit-sphere flow on the
Petersen graph with respect to $\|\cdot\|_{(t)}$, and its values $C_j$
on the spokes lie in the plane $Q(\CC\times\{0\})$.
\item The point $x$ lies in $\cO$.
\end{enumerate}
Consequently
\begin{equation}\label{eq:petersen-gap}
 \mu=\min\bigl\{\|F_{t,Q}(x)\|_2:\ t\in[0,1],\ Q\in\SO,\
   x\in\partial\cO\bigr\}>0 .
\end{equation}
\end{lem}

\begin{proof}
(i) Since $m=0$, the relations \eqref{eq:petersen-primitive} give
\eqref{eq:petersen-spokes}. The fifteen vectors lie on the unit sphere of
$\|\cdot\|_{(t)}$ because $\|Q(c_j,0)\|_{(t)}=1$ and $\alpha=\beta=0$.

(ii) We check the inequalities in \eqref{eq:petersen-domain}. Apply \Cref{lem:petersen-boundary} to the norm $\|\cdot\|_{(t)}$ and the
plane $H=Q(\CC\times\{0\})$. If an angular gap $\gamma+s_{j+1}-s_j$
vanished, we would have $\nu_{j+1}=\nu_j$ and therefore $C_{j+1}=C_j$.
Hence all gaps are positive. The pentagon with vertices $A_j$ lies in
the plane $Q(\CC\times\{h_A\})$, which avoids the origin, so
$h_A\ne0$ and therefore $h_A>0$. In the same way $h_B>0$. The mean of
the vectors $(a+p_j,h_A)$ is $(a,h_A)$, because $p$ has sum zero. By
\eqref{eq:petersen-radius} each of these vectors has Euclidean norm
$\|A_j\|_2<L$, so $\|(a,h_A)\|_2<L$. Hence $|a|<L$ and $h_A<L$, and
similarly $|b|<L$ and $h_B<L$.

It remains to prove \eqref{eq:petersen-gap}. The set
$[0,1]\times\SO\times\partial\cO$ is compact, and by (ii) the
continuous function $\|F_{t,Q}(x)\|_2$ has no zero on it, so its minimum is
positive.
\end{proof}

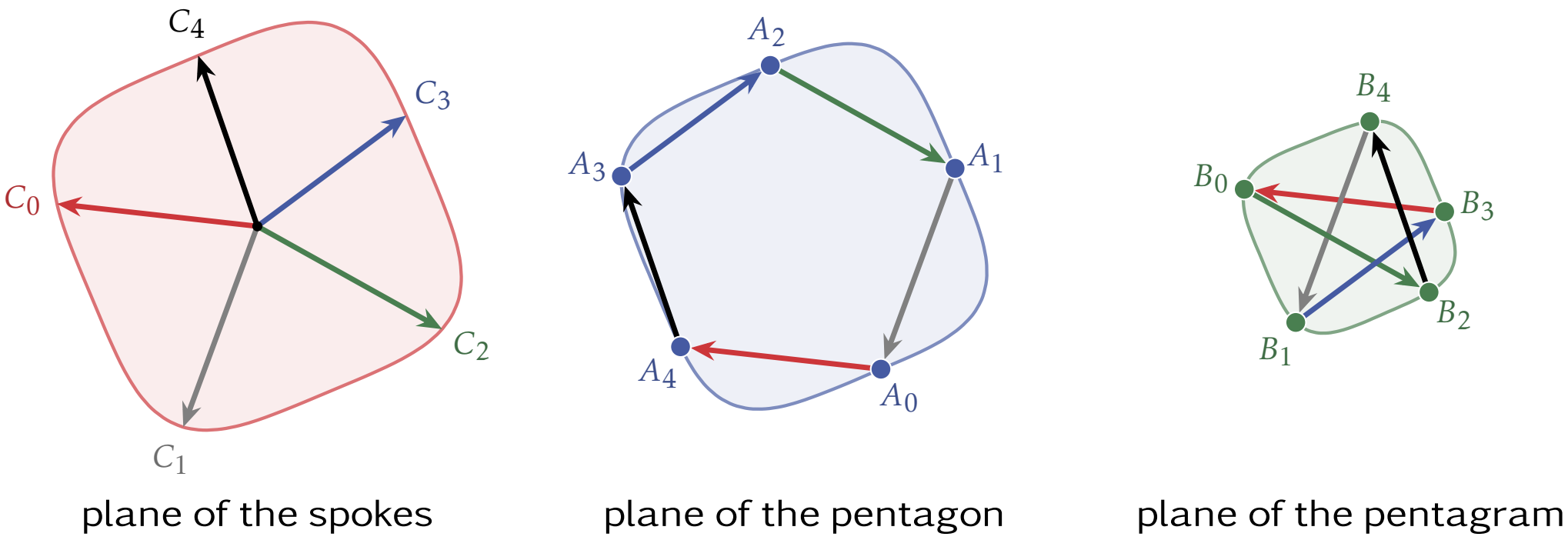
\begin{figure}[htbp]
\centering
\begin{tikzpicture}
 \begin{scope}[shift={(-4.70,0)},scale=1.55]
 \draw[draw=flowB!70,thick,fill=flowB!9] plot[smooth cycle] coordinates {(-1.076,-0.000) (-1.043,-0.091) (-1.009,-0.178) (-0.975,-0.261) (-0.941,-0.342) (-0.907,-0.423) (-0.873,-0.504) (-0.838,-0.587) (-0.800,-0.672) (-0.759,-0.759) (-0.711,-0.847) (-0.654,-0.934) (-0.585,-1.012) (-0.501,-1.075) (-0.406,-1.116) (-0.303,-1.131) (-0.198,-1.125) (-0.097,-1.105) (-0.000,-1.076) (0.091,-1.043) (0.178,-1.009) (0.261,-0.975) (0.342,-0.941) (0.423,-0.907) (0.504,-0.873) (0.587,-0.838) (0.672,-0.800) (0.759,-0.759) (0.847,-0.711) (0.934,-0.654) (1.012,-0.585) (1.075,-0.501) (1.116,-0.406) (1.131,-0.303) (1.125,-0.198) (1.105,-0.097) (1.076,-0.000) (1.043,0.091) (1.009,0.178) (0.975,0.261) (0.941,0.342) (0.907,0.423) (0.873,0.504) (0.838,0.587) (0.800,0.672) (0.759,0.759) (0.711,0.847) (0.654,0.934) (0.585,1.012) (0.501,1.075) (0.406,1.116) (0.303,1.131) (0.198,1.125) (0.097,1.105) (0.000,1.076) (-0.091,1.043) (-0.178,1.009) (-0.261,0.975) (-0.342,0.941) (-0.423,0.907) (-0.504,0.873) (-0.587,0.838) (-0.672,0.800) (-0.759,0.759) (-0.847,0.711) (-0.934,0.654) (-1.012,0.585) (-1.075,0.501) (-1.116,0.406) (-1.131,0.303) (-1.125,0.198) (-1.105,0.097)};
 \draw[vec=hue0,line width=1.3pt] (0.0000,0.0000)--(-1.1116,0.1243);
 \draw[vec=hue1,line width=1.3pt] (0.0000,0.0000)--(-0.4111,-1.1143);
 \draw[vec=hue2,line width=1.3pt] (0.0000,0.0000)--(1.0248,-0.5710);
 \draw[vec=hue3,line width=1.3pt] (0.0000,0.0000)--(0.8259,0.6143);
 \draw[vec=hue4,line width=1.3pt] (0.0000,0.0000)--(-0.3281,0.9467);
 \node[tag,text=hue0!85!black] at (-1.300,0.145) {$C_{0}$};
 \node[tag,text=hue1!85!black] at (-0.477,-1.293) {$C_{1}$};
 \node[tag,text=hue2!85!black] at (1.191,-0.663) {$C_{2}$};
 \node[tag,text=hue3!85!black] at (0.978,0.728) {$C_{3}$};
 \node[tag,text=hue4!85!black] at (-0.390,1.126) {$C_{4}$};
 \fill[ink] (0,0) circle (.8pt);
 \end{scope}
 \begin{scope}[shift={(0.00,0)},scale=1.55]
 \draw[draw=flowA!70,thick,fill=flowA!9] plot[smooth cycle] coordinates {(-0.966,0.006) (-0.940,-0.065) (-0.914,-0.133) (-0.888,-0.199) (-0.861,-0.262) (-0.835,-0.325) (-0.808,-0.389) (-0.781,-0.454) (-0.752,-0.521) (-0.722,-0.591) (-0.687,-0.665) (-0.647,-0.741) (-0.600,-0.817) (-0.542,-0.889) (-0.472,-0.949) (-0.392,-0.991) (-0.304,-1.012) (-0.213,-1.013) (-0.124,-1.000) (-0.038,-0.977) (0.044,-0.949) (0.123,-0.919) (0.201,-0.888) (0.278,-0.856) (0.354,-0.823) (0.433,-0.790) (0.515,-0.755) (0.600,-0.718) (0.688,-0.676) (0.778,-0.626) (0.864,-0.564) (0.937,-0.489) (0.988,-0.399) (1.012,-0.298) (1.011,-0.194) (0.992,-0.092) (0.963,0.006) (0.929,0.098) (0.894,0.186) (0.859,0.270) (0.825,0.351) (0.791,0.433) (0.756,0.514) (0.720,0.597) (0.680,0.681) (0.635,0.765) (0.580,0.846) (0.514,0.917) (0.434,0.973) (0.342,1.005) (0.242,1.013) (0.142,1.002) (0.047,0.978) (-0.042,0.949) (-0.124,0.918) (-0.201,0.887) (-0.274,0.856) (-0.344,0.827) (-0.413,0.799) (-0.481,0.770) (-0.549,0.741) (-0.618,0.711) (-0.687,0.677) (-0.757,0.639) (-0.826,0.595) (-0.890,0.542) (-0.944,0.479) (-0.985,0.407) (-1.008,0.328) (-1.014,0.244) (-1.006,0.161) (-0.988,0.082)};
 \draw[vec=hue0,line width=1.3pt,shorten >=2.5pt] (0.4264,-0.7929)--(-0.6851,-0.6686);
 \draw[vec=hue1,line width=1.3pt,shorten >=2.5pt] (0.8376,0.3214)--(0.4264,-0.7929);
 \draw[vec=hue2,line width=1.3pt,shorten >=2.5pt] (-0.1873,0.8923)--(0.8376,0.3214);
 \draw[vec=hue3,line width=1.3pt,shorten >=2.5pt] (-1.0132,0.2781)--(-0.1873,0.8923);
 \draw[vec=hue4,line width=1.3pt,shorten >=2.5pt] (-0.6851,-0.6686)--(-1.0132,0.2781);
 \node[dot=flowA] at (0.4264,-0.7929) {};
 \node[tag,text=flowA!85!black] at (0.534,-0.949) {$A_{0}$};
 \node[dot=flowA] at (0.8376,0.3214) {};
 \node[tag,text=flowA!85!black] at (1.018,0.381) {$A_{1}$};
 \node[dot=flowA] at (-0.1873,0.8923) {};
 \node[tag,text=flowA!85!black] at (-0.201,1.082) {$A_{2}$};
 \node[dot=flowA] at (-1.0132,0.2781) {};
 \node[tag,text=flowA!85!black] at (-1.195,0.334) {$A_{3}$};
 \node[dot=flowA] at (-0.6851,-0.6686) {};
 \node[tag,text=flowA!85!black] at (-0.807,-0.815) {$A_{4}$};
 \end{scope}
 \begin{scope}[shift={(4.70,0)},scale=1.55]
 \draw[draw=flowC!70,thick,fill=flowC!9] plot[smooth cycle] coordinates {(-0.565,-0.007) (-0.546,-0.057) (-0.527,-0.105) (-0.507,-0.151) (-0.488,-0.197) (-0.470,-0.241) (-0.451,-0.286) (-0.431,-0.331) (-0.409,-0.378) (-0.385,-0.425) (-0.357,-0.472) (-0.323,-0.515) (-0.282,-0.552) (-0.234,-0.579) (-0.180,-0.592) (-0.124,-0.592) (-0.068,-0.582) (-0.016,-0.567) (0.033,-0.549) (0.079,-0.531) (0.122,-0.512) (0.164,-0.494) (0.204,-0.476) (0.244,-0.459) (0.284,-0.441) (0.325,-0.423) (0.366,-0.403) (0.408,-0.381) (0.450,-0.356) (0.490,-0.327) (0.526,-0.291) (0.554,-0.250) (0.572,-0.203) (0.579,-0.153) (0.576,-0.102) (0.566,-0.053) (0.553,-0.007) (0.537,0.037) (0.521,0.079) (0.505,0.120) (0.489,0.159) (0.473,0.198) (0.456,0.238) (0.440,0.278) (0.422,0.320) (0.403,0.363) (0.381,0.407) (0.355,0.452) (0.323,0.496) (0.285,0.534) (0.240,0.562) (0.190,0.579) (0.137,0.583) (0.084,0.578) (0.033,0.566) (-0.016,0.551) (-0.062,0.535) (-0.107,0.518) (-0.151,0.500) (-0.195,0.483) (-0.239,0.465) (-0.285,0.447) (-0.332,0.428) (-0.380,0.407) (-0.430,0.382) (-0.479,0.352) (-0.525,0.316) (-0.563,0.271) (-0.587,0.219) (-0.596,0.162) (-0.593,0.104) (-0.582,0.047)};
 \draw[vec=hue0,line width=1.3pt,shorten >=2.5pt] (0.5209,0.0807)--(-0.5906,0.2050);
 \draw[vec=hue1,line width=1.3pt,shorten >=2.5pt] (0.1061,0.5807)--(-0.3050,-0.5336);
 \draw[vec=hue2,line width=1.3pt,shorten >=2.5pt] (-0.5906,0.2050)--(0.4342,-0.3660);
 \draw[vec=hue3,line width=1.3pt,shorten >=2.5pt] (-0.3050,-0.5336)--(0.5209,0.0807);
 \draw[vec=hue4,line width=1.3pt,shorten >=2.5pt] (0.4342,-0.3660)--(0.1061,0.5807);
 \node[dot=flowC] at (-0.5906,0.2050) {};
 \node[tag,text=flowC!85!black] at (-0.771,0.266) {$B_{0}$};
 \node[dot=flowC] at (-0.3050,-0.5336) {};
 \node[tag,text=flowC!85!black] at (-0.408,-0.694) {$B_{1}$};
 \node[dot=flowC] at (0.4342,-0.3660) {};
 \node[tag,text=flowC!85!black] at (0.576,-0.493) {$B_{2}$};
 \node[dot=flowC] at (0.5209,0.0807) {};
 \node[tag,text=flowC!85!black] at (0.708,0.114) {$B_{3}$};
 \node[dot=flowC] at (0.1061,0.5807) {};
 \node[tag,text=flowC!85!black] at (0.130,0.769) {$B_{4}$};
 \end{scope}
 \node[ptitle] at (-4.7,-2.5) {plane of the spokes};
 \node[ptitle] at (0,-2.5) {plane of the pentagon};
 \node[ptitle] at (4.7,-2.5) {plane of the pentagram};
\end{tikzpicture}
\caption{A unit-sphere flow on the Petersen graph for the $\ell_4$ norm on
$\RR^3$, computed numerically by solving $F_{1,Q}(x)=0$ for $Q$ and $x$. The
shaded regions are the sections of the unit ball by the three parallel planes
that contain the values $C_j$, $A_j$, and $B_j$. Compare \Cref{fig:pet}. The
angles between the spokes are no longer equal, but arrows of the same colour
are still equal as vectors.}\label{fig:sections}
\end{figure}

\Cref{fig:sections} shows such a zero for the $\ell_4$ norm. As in the
Euclidean case, the fifteen values lie in three parallel planes, one for each
of the three classes of edges.

\subsection{The Euclidean zero and the cyclic symmetry}

We next show that the normalized error map at $t=0$ has a unique
zero in $\overline\cO$, corresponding to \Cref{fig:sphere}, and that
the derivative of its first ten components is invertible there.
At $t=0$ the norm $\|\cdot\|_{(0)}$ is the Euclidean norm, which
every rotation preserves, so $F_{0,Q}$ does not depend on $Q$. We
denote it by $F_0$, and we write $\Fb(x)=(m,\alpha,\hb_0,\hb_1)$ for
its first ten real components. Both are smooth maps on $\Pi$, since
$c_j=\nu_j$ and the errors are real polynomials in $h_A$, $h_B$, and the
real and imaginary parts of $a$, $b$, and the $c_j$. Put
\[
 \kappa_A=\frac1{\omega^{-1}-1},\qquad
 \kappa_B=\frac1{1-\omega^{-2}} .
\]
The moduli of these numbers,
\[
 r_A=|\kappa_A|=\frac1{2\sin(\pi/5)},\qquad
 r_B=|\kappa_B|=\frac1{2\sin(2\pi/5)},
\]
are the circumradii of the regular pentagon and of the regular
pentagram with sides of length one. Both are less than one.

\begin{lem}\label{lem:petersen-euclidean}
The map $F_0$ has exactly one zero in $\overline\cO$, the point
\[
 x_*=\bigl(0,\,0,\,0,\,\sqrt{1-r_A^2},\,\sqrt{1-r_B^2}\bigr),
\]
and the derivative $\dd\Fb(x_*)$ is an invertible linear map from
$\Pi$ to $\RR^{10}$.
\end{lem}

\begin{proof}
\emph{Uniqueness.} Let $x\in\overline\cO$ be a zero of $F_0$. By \Cref{lem:petersen-zero} we have
$x\in\cO$. Moreover $c_j=\nu_j$ and $m=0$, and the points $P_j=a+p_j$
satisfy
\begin{equation}\label{eq:petersen-chords}
 |P_j|=\rho,\qquad P_{j-1}-P_j=\nu_j,\qquad\text{where }
 \rho=\sqrt{1-h_A^2}.
\end{equation}
We first show that all angular gaps are smaller than $\pi$. The arguments of
$\nu_0,\ldots,\nu_4$ increase by the angular gaps, which
are positive and have sum $2\pi$. If some gap were at least $\pi$, the five numbers $\nu_j$ would lie in a closed half-plane bounded by a
line through the origin, and $\sum_j\nu_j=0$ would put them all on this
line, whereas they are five distinct numbers of modulus one.

Next we show that all gaps are equal. By \eqref{eq:petersen-chords}
consecutive points $P_{j-1}$ and $P_j$ lie on the
circle of radius $\rho$ about the origin at distance one. Hence
$P_j=e^{\pm i\psi}P_{j-1}$, where $\psi\in(0,\pi]$ is given by
$2\rho\sin(\psi/2)=1$. If $\psi=\pi$, or if the signs at two
consecutive steps differ, then $P_{j-1}-P_j=-(P_j-P_{j+1})$ for some
$j$, that is, $\nu_{j+1}=-\nu_j$, and the gap between $\nu_j$ and $\nu_{j+1}$
would be $\pi$. Therefore $\psi<\pi$, and the same sign occurs at all
five steps. Then $\nu_{j+1}=e^{\pm i\psi}\nu_j$ for all $j$ by
\eqref{eq:petersen-chords}, with this sign. Since the gaps lie in $(0,\pi)$,
the sign is positive and every gap equals $\psi$. The gaps have sum
$2\pi$, so $\psi=\gamma$ and all the $s_j$ are equal.
Their sum is zero, hence $s=0$.

It remains to locate the two centroids. Now $c_j=\omega^j$, and \eqref{eq:petersen-primitive} gives
$p_j=\kappa_A\omega^j$ and $q_j=\kappa_B\omega^j$. The five points
$\kappa_A\omega^j$ lie on the circle of radius $r_A$ about the origin
and, by \eqref{eq:petersen-chords}, on the circle of radius $\rho$ about $-a$.
Two distinct circles meet in at most two points, so $a=0$ and
$\rho=r_A$, that is, $h_A=\sqrt{1-r_A^2}$. In the same way $b=0$ and
$h_B=\sqrt{1-r_B^2}$. Thus $x=x_*$. Conversely $x_*$ lies in $\cO$,
because $L>1$, and it is a zero of $F_0$.

\smallskip\noindent\emph{Nondegeneracy.} Let
$(\dot s,\dot a,\dot b,\dot h_A,\dot h_B)\in\Pi$ be a vector in the
kernel of $\dd\Fb(x_*)$, and denote by a dot the derivative at $x_*$
in this direction of any other quantity. Then
$\dot c_j=i\dot s_jc_j$ and $\dot m=0$, so \eqref{eq:petersen-primitive}
gives
\begin{equation}\label{eq:petersen-dotchord}
 \dot P_{j-1}-\dot P_j=i\dot s_j\,c_j .
\end{equation}
Near $x_*$ the points $P_j$ are nonzero, and we write
$P_j=\rho_je^{i\vartheta_j}$ with smooth functions $\rho_j$ and
$\vartheta_j$. Since $\alpha_j=\rho_j^2+h_A^2-1$ and $\dot\alpha_j=0$,
the derivatives $\dot\rho_j$ are all equal to
$\dot\rho=-h_A\dot h_A/r_A$. By \eqref{eq:petersen-primitive},
\[
 \rho_{j-1}^2+\rho_j^2
   -2\rho_{j-1}\rho_j\cos(\vartheta_j-\vartheta_{j-1})
 =|P_{j-1}-P_j|^2=|c_j-m|^2 .
\]
At $x_*$ we have $m=0$ and $\dot m=0$, so the derivative of the
right-hand side is $2\re(\overline{c_j}\,\dot c_j)=0$. At $x_*$ we
also have $\rho_j=r_A$ and $\vartheta_j-\vartheta_{j-1}\equiv\gamma\pmod{2\pi}$, so
the derivative of the left-hand side gives
\[
 4r_A(1-\cos\gamma)\,\dot\rho
   +2r_A^2\sin\gamma\,(\dot\vartheta_j-\dot\vartheta_{j-1})=0 .
\]
Summing over $j$ gives $\dot\rho=0$. Hence $\dot h_A=0$, and the
numbers $\dot\vartheta_j$ are all equal to a number $\dot\vartheta$.
Thus $\dot P_j=i\dot\vartheta P_j$, and \eqref{eq:petersen-dotchord} gives
$\dot s_j=\dot\vartheta$ for all $j$. Since $\sum_j\dot s_j=0$, we
obtain $\dot s=0$ and $\dot P_j=0$ for all $j$. As $a$ is the mean of
the $P_j$, also $\dot a=0$. Finally $\dot c=0$ implies $\dot q=0$, and
from $\beta_j=|b+q_j|^2+h_B^2-1$ we get, at $x_*$,
\[
 \dot\beta_j=2\re\bigl(\overline{\kappa_B}\,\omega^{-j}\dot b\bigr)
   +2h_B\dot h_B,\qquad
 \dot{\hb}_0=2h_B\dot h_B,\qquad
 \dot{\hb}_1=\kappa_B\,\overline{\dot b} .
\]
These two derivatives vanish, so $\dot h_B=0$ and $\dot b=0$. The
kernel of $\dd\Fb(x_*)$ is therefore trivial, and $\Pi$ has dimension
ten.
\end{proof}

The rotation of the Petersen graph that takes $v_j$ to $v_{j+1}$ and $w_j$
to $w_{j+1}$ relabels the edge values of a flow. We now record how this
relabelling acts on the parameters and on the errors. The index shift turns
all directions by $\omega^{-1}$, and we compensate for this by turning the
frame.

For a complex number $\xi$ of modulus one let
$R_\xi(w,h)=(\xi w,h)$ be the rotation about the vertical axis.
Define linear maps $T$ of $\Pi$ and $U$ of $Y$ by
\begin{equation}\label{eq:petersen-actions}
 \begin{aligned}
 T(s,a,b,h_A,h_B)&=\bigl((s_{j+1})_j,\ \omega^{-1}a,\ \omega^{-1}b,\
   h_A,\ h_B\bigr),\\
 U(m,\alpha,y_0,y_1,y_2)&=\bigl(\omega^{-1}m,\ (\alpha_{j+1})_j,\
   y_0,\ \omega y_1,\ \omega^2y_2\bigr).
 \end{aligned}
\end{equation}
Both maps preserve the Euclidean norm and have order five, so their
real determinants are equal to one. The map
$T$ preserves $\cO$.

\begin{lem}\label{lem:petersen-symmetry}
For all $t\in[0,1]$, $Q\in\SO$, and $x\in\Pi$,
\begin{equation}\label{eq:petersen-equivariance}
 F_{t,QR_\omega}(Tx)=U\,F_{t,Q}(x).
\end{equation}
\end{lem}

\begin{proof}
Mark with a prime the quantities formed at $Tx$ with the frame
$QR_\omega$. Then $\nu'_j=\omega^{-1}\nu_{j+1}$, and
\begin{equation}\label{eq:petersen-normsym}
 \|QR_\omega(\omega^{-1}w,h)\|_{(t)}=\|Q(w,h)\|_{(t)}\qquad
 \text{for all }(w,h)\in\CC\times\RR .
\end{equation}
Hence $c'_j=\omega^{-1}c_{j+1}$ and $m'=\omega^{-1}m$. The sequences
$(\omega^{-1}p_{j+1})_j$ and $(\omega^{-1}q_{j+1})_j$ have sum zero and
satisfy \eqref{eq:petersen-primitive} for the numbers $c'_j-m'$, so they are
$p'$ and $q'$. By \eqref{eq:petersen-normsym} we obtain
$\alpha'_j=\alpha_{j+1}$ and $\beta'_j=\beta_{j+1}$, and therefore
$\hb'_l=\omega^l\hb_l$.
\end{proof}

In geometric terms, the vectors $A_j$, $B_j$, and $C_j$ of
\Cref{lem:petersen-zero} formed at $(QR_\omega,Tx)$ are those formed at $(Q,x)$
with the index $j$ replaced by $j+1$.

\subsection{The degree argument}

We use the Brouwer degree to pass from the Euclidean norm to the given
norm. For a bounded open set $W\subset\RR^n$ and a continuous
map $\Psi\colon\overline W\to\RR^n$ with $0\notin\Psi(\partial W)$,
we abbreviate the Brouwer degree $\deg(\Psi,W,0)$ to $\deg(\Psi,W)$.
This degree is integer-valued. We use the following four standard
properties. For (D1)--(D3) see~\cite[Theorems~3.9 and~3.15]{BFPS23},
and for (D4) see the product formula~\cite[Theorem~2.19]{Teschl}.

\begin{enumerate}[label=\textup{(D\arabic*)},leftmargin=2.85em]
\item \emph{Additivity.} If finitely many pairwise disjoint open
subsets $W_i$ of $W$ together contain all zeros of $\Psi$, then $\Psi$
has no zero on any $\partial W_i$, and
$\deg(\Psi,W)=\sum_i\deg(\Psi,W_i)$.
\item \emph{Homotopy invariance.} If $\Psi_\lambda\colon\overline
W\to\RR^n$, $0\le\lambda\le1$, are maps such that $\Psi_\lambda(x)$ is
continuous in $(\lambda,x)$ and no $\Psi_\lambda$ has a zero on
$\partial W$, then $\deg(\Psi_0,W)=\deg(\Psi_1,W)$.
\item \emph{Regular zeros.} If $\Psi$ is differentiable with
invertible derivative at each of its zeros in $W$, then these zeros
are finite in number and $\deg(\Psi,W)$ is the sum of the signs of the
determinants of the derivatives at the zeros.
\item \emph{Linear changes of variables.} If $N_1$ and $N_2$ are
linear automorphisms of $\RR^n$, then
\[
 \deg\bigl(N_2\circ\Psi\circ N_1^{-1},N_1(W)\bigr)
   =\sign(\det N_1)\,\sign(\det N_2)\,\deg(\Psi,W).
\]
\end{enumerate}

We use the degree for maps from open subsets of $\CC\times\Pi$ to $Y$.
Both spaces have real dimension twelve, and we fix linear
identifications of them with $\RR^{12}$. By (D4) another choice
changes all degrees by a common sign.

We can now prove the strictly convex case. For the fixed norm $\|\cdot\|$ it
is contained in the following proposition.

\begin{prop}\label{prop:petersen-strict}
There are a rotation $Q\in\SO$ and a point $x\in\cO$ such that
$F_{1,Q}(x)=0$.
\end{prop}

By \Cref{lem:petersen-zero}(i) such a zero is a unit-sphere flow with respect
to the given norm $\|\cdot\|_{(1)}$ whose values on the spokes lie in
a common two-dimensional subspace. The proof of the proposition uses the
lemmas below. We argue by contradiction and suppose that
\begin{equation}\label{eq:petersen-supp}
 F_{1,Q}(x)\ne0\qquad\text{for all }Q\in\SO\text{ and }
 x\in\overline\cO .
\end{equation}

The map $F_{t,Q}$ has two more components than parameters. We add a complex
parameter $z$ that controls both the norm and the frame. Let $\DD=\{z\in\CC:|z|<1\}$. For $z=re^{i\theta}$ put
\[
 t(r)=\max\{0,2r-1\},\qquad Q_\theta=R_{e^{2i\theta}} .
\]
Fix $\varepsilon$ with $0<\varepsilon<\mu$, where $\mu$ is the number
of \eqref{eq:petersen-gap}, and define
$\Phi\colon\overline\DD\times\overline\cO\to Y$ by
\begin{equation}\label{eq:petersen-disc}
 \Phi(z,x)=F_{t(r),Q_\theta}(x)
   +\bigl(0,\,0,\,0,\,0,\,\varepsilon(1-r^2)\,\bar z\bigr).
\end{equation}
The second term is a small perturbation of the last component. It vanishes
on the boundary of the disc and makes the zero at the centre regular. For
$r\le1/2$ we have $t(r)=0$ and $F_{t(r),Q_\theta}=F_0$, so $\Phi$
is continuous, also at $z=0$. We check that $\Phi$ has no zero on the boundary of $\DD\times\cO$. If
$|z|=1$, the perturbation vanishes and $t(r)=1$, so $\Phi(z,x)\ne0$ by
\eqref{eq:petersen-supp}. If $x\in\partial\cO$, then
$\|F_{t(r),Q_\theta}(x)\|_2\ge\mu$ by \eqref{eq:petersen-gap}, whereas the
perturbation has norm less than $\varepsilon<\mu$. Hence
$\deg(\Phi,\DD\times\cO)$ is defined. We compute it in two ways.

The frame $Q_\theta$ turns twice as $\theta$ runs from $0$ to $2\pi$. Such a
loop is contractible in $\SO$, and this makes the degree vanish.

\begin{lem}\label{lem:petersen-degzero}
$\deg(\Phi,\DD\times\cO)=0$.
\end{lem}

\begin{proof}
For a Euclidean unit vector $u$ let
$S_u(w)=2\langle u,w\rangle u-w$ be the half-turn about the line
through $u$. For $\tau\in[0,1]$ put
\[
 Q_{\theta,\tau}=S_{u(\theta,\tau)}S_{(1,0)},\qquad
 u(\theta,\tau)=\bigl(\cos(\tau\pi/2)\,e^{i\theta},\
   \sin(\tau\pi/2)\bigr)\in\CC\times\RR .
\]
Since $S_{(\xi,0)}(w,h)=(\xi^2\bar w,-h)$ for every complex number
$\xi$ of modulus one, we have $Q_{\theta,0}=Q_\theta$. The rotation
$Q_{\theta,1}=S_{(0,1)}S_{(1,0)}$ does not depend on $\theta$. Thus
the rotations $Q_{\theta,\tau}$ contract the loop
$\theta\mapsto Q_\theta$ in $\SO$.

Consider the two homotopies
\[
 F_{t(r),Q_\theta}(x)
   +\bigl(0,0,0,0,(1-\tau)\varepsilon(1-r^2)\bar z\bigr)
 \qquad\text{and}\qquad
 F_{t(r),Q_{\theta,\tau}}(x),\qquad 0\le\tau\le1 .
\]
Both are continuous on $\overline\DD\times\overline\cO\times[0,1]$,
again because $F_{t(r),Q}=F_0$ for $r\le1/2$. Neither has a zero on
the boundary of $\DD\times\cO$, by \eqref{eq:petersen-gap} and \eqref{eq:petersen-supp},
which hold for every frame. The first homotopy starts at $\Phi$, and
its final map is the initial map of the second. By (D2) the degree of
$\Phi$ equals the degree of the map
\[
 \Phi_1(z,x)=F_{t(|z|),Q_{0,1}}(x).
\]
This map satisfies $\Phi_1(\bar z,x)=\Phi_1(z,x)$. The reflection
$(z,x)\mapsto(\bar z,x)$ preserves $\DD\times\cO$ and has determinant
$-1$, so (D4) gives
$\deg(\Phi_1,\DD\times\cO)=-\deg(\Phi_1,\DD\times\cO)$. Hence this
degree is zero.
\end{proof}

For the second computation we split the disc into a small disc around $0$ and the remaining annulus. The
centre contributes the Euclidean zero.

\begin{lem}\label{lem:petersen-local}
There is a number $\delta$ with $0<\delta<1/2$ such that $(0,x_*)$ is
the only zero of $\Phi$ in
$\{|z|\le\delta\}\times\overline\cO$, and
$\deg\bigl(\Phi,\{|z|<\delta\}\times\cO\bigr)=\pm1$.
\end{lem}

\begin{proof}
For $|z|\le1/2$, we have 
$\Phi(z,x)=\bigl(\Fb(x),\ \hb_2(x)+\varepsilon(1-|z|^2)\bar z\bigr)$,
where $\hb_2(x)$ is the last component of $F_0(x)$. This map is
smooth near $(0,x_*)$, and $\Phi(0,x_*)=F_0(x_*)=0$. Its derivative at
$(0,x_*)$ maps $(\dot z,\dot x)$ to
\[
 \bigl(\dd\Fb(x_*)\dot x,\ \dd\hb_2(x_*)\dot x
   +\varepsilon\,\overline{\dot z}\bigr),
\]
which is invertible by \Cref{lem:petersen-euclidean}. Hence $(0,x_*)$
is isolated. Indeed, an invertible linear map is bounded below in norm
on the unit sphere, whereas the error in the linear approximation is
of smaller order than the distance to $(0,x_*)$.

Suppose that there is no $\delta$ as in the first assertion. Then
there are zeros $(z_n,x_n)\ne(0,x_*)$ of $\Phi$ with $z_n\to0$ and
$x_n\in\overline\cO$. After passing to a subsequence, $x_n$ converges
to a point $x\in\overline\cO$, and $F_0(x)=\Phi(0,x)=0$. By
\Cref{lem:petersen-euclidean} we get $x=x_*$, so the zeros $(z_n,x_n)$ converge
to $(0,x_*)$, which contradicts the previous paragraph. The value of
the degree now follows from (D3).
\end{proof}

On the annulus we use symmetry. A shift of the index $j$ by one turns the
frame by $2\pi/5$. Since $Q_\theta$ turns twice as fast as $z$, a rotation of
the disc through $2\pi/5$ corresponds to a shift by two. Accordingly, let
$\sigma$
be the linear automorphism $\sigma(z,x)=(\omega z,T^2x)$ of
$\CC\times\Pi$. It has order five and preserves $\DD\times\cO$, and the
symmetry of \Cref{lem:petersen-symmetry} extends to $\Phi$ as follows.

\begin{lem}\label{lem:petersen-discsym}
For all $(z,x)\in\overline\DD\times\overline\cO$, we have 
$\Phi(\sigma(z,x))=U^2\,\Phi(z,x)$.
\end{lem}

\begin{proof}
Replacing $z$ by $\omega z$ leaves $r$ unchanged and replaces
$Q_\theta$ by $Q_{\theta+\gamma}=Q_\theta R_\omega^2$. Two
applications of \eqref{eq:petersen-equivariance} give
$F_{t,Q_\theta R_\omega^2}(T^2x)=U^2F_{t,Q_\theta}(x)$.
For $z=0$ the frame plays no role. The last
component of the second term of \eqref{eq:petersen-disc} is multiplied by
$\bar\omega=\omega^4$, which is the factor by which $U^2$ acts on the
last coordinate of $Y$.
\end{proof}

\begin{figure}[htbp]
\centering
\begin{tikzpicture}
 \begin{scope}[shift={(-3.6,0)}]
  \foreach \l in {0,...,4}
   \fill[hue\l!24] ({72*\l}:.62) arc ({72*\l}:{72*\l+72}:.62)--({72*\l+72}:1.95) arc ({72*\l+72}:{72*\l}:1.95)--cycle;
  \fill[accent!8] (0,0) circle (.62);
  \foreach \l in {0,...,4}{
   \draw[ink!70,densely dashed] ({72*\l}:.62)--({72*\l}:1.95);
   \node[font=\small,text=hue\l!80!black] at ({36+72*\l}:1.3) {$\mathcal A_{\l}$};
   \draw[hue\l,->,line width=1.1pt] ({72*\l+48}:2.15) arc ({72*\l+48}:{72*\l+96}:2.15);}
  \draw[ink,thick] (0,0) circle (1.95); \draw[accent,thick] (0,0) circle (.62);
  \node[dot=accent] at (0,0) {}; \node[tag,below=2pt] at (0,0) {$0$};
 \end{scope}
 \draw[ink!70,thick,->] (-.95,0)--(.75,0);
 \begin{scope}[shift={(3.4,0)}]
  \foreach \l in {0,...,4}{
   \coordinate (i) at ({72*\l}:.75); \coordinate (k) at ({72*\l+72}:.75);
   \coordinate (o) at ({72*\l}:2.1); \coordinate (q) at ({72*\l+72}:2.1);
   \coordinate (m) at ({72*\l+36}:{1.425*cos(36)});
   \fill[hue\l!24] (i)--(o)--(q)--(k)--cycle;
   \foreach \x in {i,k,o,q} \draw[hue\l!65,thin] (m)--(\x);
   \draw[hue\l!65,thin] (m)--($(i)!.5!(k)$) (m)--($(o)!.5!(q)$) (m)--($(i)!.5!(o)$) (m)--($(k)!.5!(q)$);
   \fill[hue\l] (m) circle (1.3pt);}
  \foreach \l in {0,...,4}{
   \draw[ink,thick] ({72*\l}:2.1)--({72*\l+72}:2.1); \draw[accent,thick] ({72*\l}:.75)--({72*\l+72}:.75);
   \draw[ink!70] ({72*\l}:.75)--({72*\l}:2.1);
   \fill[ink] ({72*\l}:2.1) circle (1.2pt) ({72*\l}:.75) circle (1.2pt) ({72*\l}:1.425) circle (1pt);}
 \end{scope}
\end{tikzpicture}
\caption{The annulus $\delta<|z|<1$. On the left, $\sigma$ turns the disc through
$2\pi/5$ and takes each sector $\mathcal A_l$ to $\mathcal A_{l+1}$, so only the
centre is fixed. On the right, the closed annulus is replaced by the region
between two concentric pentagons. Its five trapezoids and their barycentric
subdivisions are permuted by the same rotation.}\label{fig:sectors}
\end{figure}
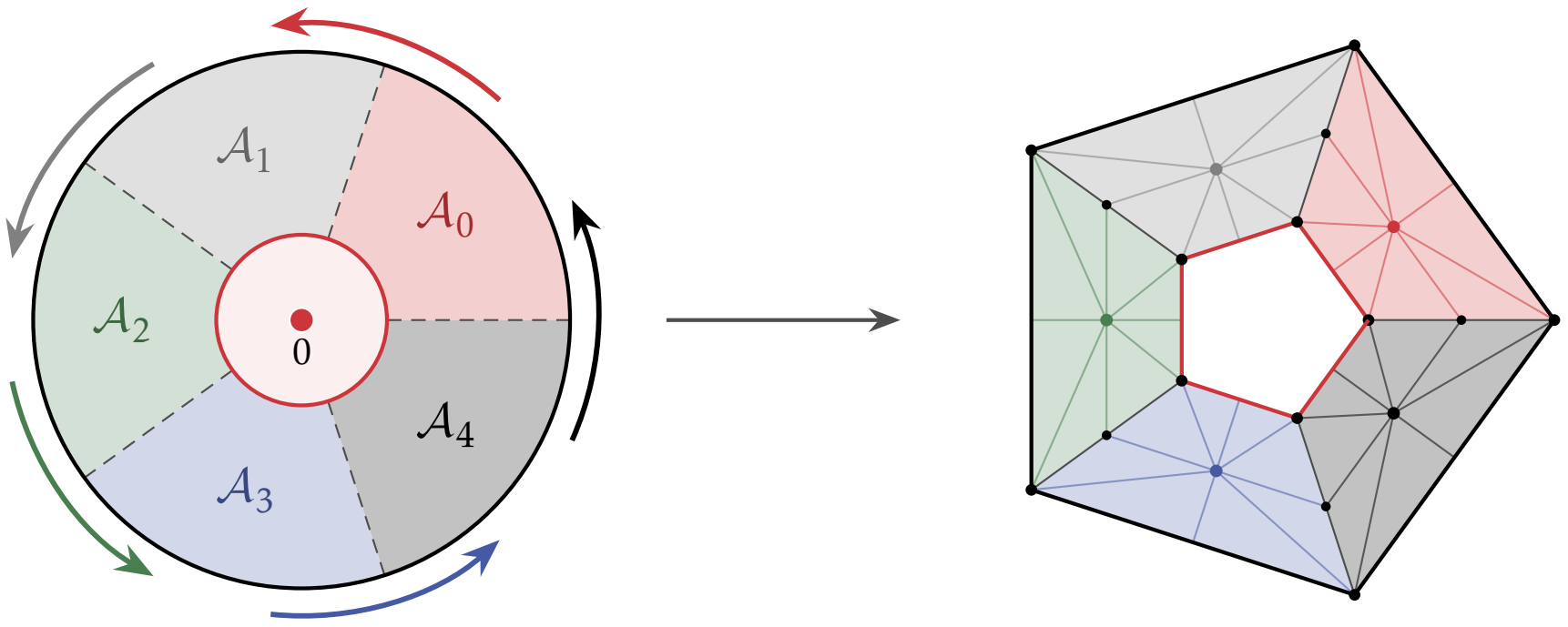

\begin{lem}\label{lem:petersen-annulus}
Let $\delta$ be as in \Cref{lem:petersen-local} and let
$\mathcal A=\{z\in\CC:\delta<|z|<1\}$. Then
$\deg(\Phi,\mathcal A\times\cO)$ is divisible by five.
\end{lem}

\begin{proof}
The idea is that $\sigma$ permutes the zeros of $\Phi$ over the annulus
without fixing any of them, so that they come in orbits of five. To make this
precise without assuming that the zeros are isolated, we compare two
equivariant maps on the boundary.

\smallskip\noindent\emph{Passing to the boundary.}
Put $W=\mathcal A\times\cO$ and orient $M=\partial W$ as the boundary
of $W$. Since $\overline\cO$ is a closed ten-dimensional ball up to
homeomorphism, $\overline W$ is homeomorphic to
$S^1\times[\delta,1]\times\overline B^{10}$ and $M$ to
$S^1\times S^{10}$. By \Cref{lem:petersen-local}, \eqref{eq:petersen-gap} and
\eqref{eq:petersen-supp}, $\Phi$ has no zero on $M$. The boundary
formula for the Brouwer degree gives
\[
 \deg(\Phi,W)=\deg f,\qquad
 f\colon M\longrightarrow S(Y),\qquad f=\Phi/\|\Phi\|_2,
\]
where $S(Y)$ is the Euclidean unit sphere in $Y$, of dimension eleven.

\smallskip\noindent\emph{A free action.}
The cyclic group of order five acts freely on the compact oriented
$11$-manifold $M$ via $\sigma$, since $|z|\ge\delta>0$. To triangulate
$M$ equivariantly, use radial maps to replace the two closed discs in
$\overline\cO$ by regular pentagons and the closed annulus by the
region between two concentric homothetic regular pentagons.
The five angular gaps in \eqref{eq:petersen-domain} identify the
$s$-factor of $\overline\cO$ with a simplex on which $T^2$ permutes
the coordinates cyclically. The five sectors
$\mathcal A_l=\{z\in\mathcal A:2\pi l/5<\arg z<2\pi(l+1)/5\}$ become
five trapezoids, as in \Cref{fig:sectors}. Barycentric subdivision of the product cell structure
induces an equivariant triangulation of $M$.

\smallskip\noindent\emph{Comparing with a constant map.}
By \Cref{lem:petersen-discsym}, $f$ is equivariant for the action
on $S(Y)$ generated by $U^2$. This action fixes $(0,0,1,0,0)$
by \eqref{eq:petersen-actions}, so the constant map to this point is
also equivariant. Both actions preserve orientation since the group
has odd order. By Vre\'cica and \v Zivaljevi\'c~\cite[Proposition~11
and Remark~12]{VZ11}, the degrees of these two
maps agree modulo five. The reason is that $S(Y)$ is $10$-connected, so the
two maps are equivariantly homotopic on the $10$-skeleton of $M$, and the
remaining differences on the $11$-simplices come in free orbits of five equal
contributions. The constant map has degree zero. Hence
$\deg(\Phi,W)\equiv0\pmod 5$.
\end{proof}

The two computations are incompatible, which proves the proposition.

\begin{proof}[Proof of \Cref{prop:petersen-strict}]
Suppose that \eqref{eq:petersen-supp} holds, and let $\delta$ be as in
\Cref{lem:petersen-local}. The map $\Phi$ has no zero with $|z|=\delta$, so by
(D1)
\[
 \deg(\Phi,\DD\times\cO)
   =\deg\bigl(\Phi,\{|z|<\delta\}\times\cO\bigr)
    +\deg(\Phi,\mathcal A\times\cO).
\]
By \Cref{lem:petersen-local,lem:petersen-annulus} the right-hand side is congruent to
$\pm1$ modulo five, whereas the left-hand side is zero by
\Cref{lem:petersen-degzero}. This contradiction shows that \eqref{eq:petersen-supp}
fails. Hence $F_{1,Q}(x)=0$ for some $Q\in\SO$ and some
$x\in\overline\cO$, and $x\in\cO$ by \Cref{lem:petersen-zero}(ii).
\end{proof}

To complete the proof of the theorem, it remains to pass from strictly convex
norms to arbitrary ones.

\begin{proof}[Proof of \Cref{thm:petersen}]
For a strictly convex norm the theorem follows from
\Cref{prop:petersen-strict} and \Cref{lem:petersen-zero}(i). Let $\|\cdot\|$ now be an
arbitrary norm on $\RR^3$. For every integer $n\ge1$ the norm
\[
          \|w\|^{(n)}=\|w\|+\tfrac1n\|w\|_2
\]
is strictly convex, so there is a unit-sphere flow with respect to
$\|\cdot\|^{(n)}$, with edge values $A^{(n)}_j$, $B^{(n)}_j$, and
$C^{(n)}_j$, whose values on the five spokes lie in a common
two-dimensional subspace. All these edge values lie in the unit ball
of $\|\cdot\|$, which is compact. Pass to a subsequence along which
the fifteen vectors converge. The limits satisfy \eqref{eq:petersen-spokes}.
They lie on $\SSS^2_{\|\cdot\|}$, because $\|\cdot\|^{(n)}$ converges
to $\|\cdot\|$ uniformly on the unit ball of $\|\cdot\|$. Any three of
the vectors $C^{(n)}_j$ have determinant zero, and this passes to the
limit, so the five limiting values on the spokes lie in a common
two-dimensional subspace. As observed after the statement of the
theorem, they cannot all lie on a line.
\end{proof}

\begingroup
\revisioncolour
\smallskip\noindent\emph{Strong Petersen-colourings.}
Fu et al.~\cite[Theorem~2.1 and Corollary~2.4]{FLTY2026} transfer
unit-sphere flows for standard $\ell_p$ norms along strong
Petersen-colourings. Their argument and \Cref{thm:petersen} give
a unit-sphere flow on every strongly Petersen-colourable cubic graph
for every norm in dimension at least three.

Indeed, let $P$ be the Petersen graph. A strong Petersen-colouring of a
cubic graph $G$ maps the three edges at each vertex $v$ bijectively
onto the three edges at a vertex $h(v)$ of $P$, and the edges $uv$
with $h(u)=h(v)$ form the cut of some $X\subseteq V(G)$.
Restrict the norm to a three-dimensional subspace and take the flow
on $P$ given by \Cref{thm:petersen}. Copy the value of each edge of
$P$ to its preimages. At $v$ copy the directions of
the three edges at $h(v)$, reversing all three if $v\in X$.
Before these reversals, the two ends of an edge $uv$ both point in
or both point out precisely when $h(u)=h(v)$. Exactly these edges
have one end in $X$ and one outside. Thus the local directions give
a consistent orientation. Each vertex equation is preserved up to sign. Moreover, the preimages of the spokes form
a perfect matching whose values lie in a common plane.
\endgroup

\section{Open questions}\label{sec:questions}

\begin{enumerate}[leftmargin=2.1em,label=\textup{(\arabic*)},itemsep=1.3ex,parsep=.5ex]
\item \textbf{The optimal uniform bound.}
Let
\[
 C_2=\sup\{\varphi_{2,\|\cdot\|}(G):
 G\text{ is bridgeless and }\|\cdot\|\text{ is a norm on }\RR^2\}.
\]
\Cref{thm:uniform-arbitrary-norm-three} gives $C_2\le3$. Write $P$ for
the Petersen graph. G\'aborik et al.~\cite[Proposition~20 and
Table~2]{ManhattanChebyshevFlows} give
$\varphi_{2,\|\cdot\|_\infty}(P)=5/2$. A stronger lower bound follows
from a recent preprint~\cite[Corollary~6.2]{PetersenComplex}.
Let $P_\Delta$ be obtained by replacing each vertex of $P$ by a
triangle and attaching its three incident edges to distinct vertices
of that triangle. Then
\[
 3\ge C_2\ge\varphi_{2,\|\cdot\|_2}(P_\Delta)
 >\varphi_{2,\|\cdot\|_2}(P)=1+\sqrt{7/3}.
\]
What is the exact value of $C_2$? In particular, is $C_2<3$?

\item \textbf{Unit-sphere flows in three dimensions.}
Does every bridgeless graph admit a unit-sphere flow for every norm on
$\RR^3$? See also the discussion in~\cite{HMM26}. The Euclidean
case is Jain's conjecture~\cite{Ja07}, addressed
in~\cite{Ul26,Ul26Lean}. The Chebyshev case was proved
in~\cite[Proposition~10]{ManhattanChebyshevFlows}
and~\cite[Theorem~1.7(2)]{LLLS2026}. An affirmative answer is
conjectured for the Manhattan norm
in~\cite[Conjecture~11]{ManhattanChebyshevFlows} and for every standard
$\ell_p$ norm in~\cite[Conjecture~5.5]{LLLS2026}. For an arbitrary
norm, \Cref{cor:four-flow-unit-sphere} settles the question for graphs
with a nowhere-zero $4$-flow, and \Cref{thm:petersen} settles it for
the Petersen graph.

\item \textbf{Determining the norm from flow numbers.}
Suppose that two norms $\|\cdot\|_a$ and $\|\cdot\|_b$ on $\RR^2$
satisfy
\[
 \varphi_{2,\|\cdot\|_a}(G)=\varphi_{2,\|\cdot\|_b}(G)
 \quad\text{for every finite bridgeless graph }G.
\]
Must there be an invertible linear map $T$ with
$\|Tx\|_b=\|x\|_a$ for all $x\in\RR^2$?
Conversely, a linear isometry preserves all the flow numbers, since it
acts on the edge values. The question thus asks how much of the unit ball
the flow numbers determine. \Cref{thm:plane} shows that knowing which
cubic graphs have flow number $2$ gives very little information. For
example, a disc and a regular hexagon give the same criterion, although
no invertible linear map takes one to the other.

Here the same two norms must work for every graph. In the duality
conjecture of Li et al.~\cite[Conjecture~5.2]{LLLS2026}, given a
graph $G$ and an exponent $p\in[1,2]$, the matching exponent
$q\in[2,\infty]$ may depend on $G$. They also report a proposal of
Rieg to take conjugate exponents, $1/p+1/q=1$. If this equality of
flow numbers held for every graph for a fixed $1<p<2$ and its
conjugate $q$, it would give a negative answer to our question, since
$\ell_p^2$ and $\ell_q^2$ are then not linearly isometric. Indeed,
the $\ell_q$ unit circle is $C^2$ everywhere, whereas the $\ell_p$
unit circle fails to be $C^2$ at $(1,0)$.
\end{enumerate}

In questions~(1) and~(2) it suffices to consider cubic graphs.
Discard isolated vertices and treat cycle components separately,
since they admit a constant unit flow. Suppress vertices of degree
two, setting aside any loops that arise. A flow on a suppressed edge
extends along the corresponding path with the same value, and a loop
can be given any unit vector. Replace each vertex of degree greater
than three by a cycle, attaching its incident edges to distinct
vertices of that cycle~\cite[Proposition~7]{NZF}.
The resulting graph is cubic and bridgeless. Summing the flow
equations around each new cycle gives conservation at the original
vertex and leaves all original edge values unchanged.

\Needspace{8\baselineskip}
\phantomsection
\addcontentsline{toc}{section}{References}
\begingroup
\small
\raggedright
\setlength{\bibsep}{.30em plus .05em minus .04em}
\setlength{\parskip}{0pt}

\endgroup
\end{document}